\documentclass[a4paper]{amsart}
\usepackage[top=34mm, bottom=34mm, outer=30mm, inner=30mm, marginparwidth=20mm]{geometry}

\usepackage{amsmath,amssymb,amsthm}
\usepackage{enumerate}
\usepackage{tikz-cd}
\usepackage{float}
\usepackage[backend=biber,style=alphabetic]{biblatex}
\usepackage{hyperref}
\usepackage{booktabs}
\usepackage{microtype}
\usepackage{booktabs}
\usepackage{longtable}
\usepackage{placeins}

\theoremstyle{plain}
\newtheorem{theorem}{Theorem}[section]
\newtheorem{proposition}[theorem]{Proposition}
\newtheorem{lemma}[theorem]{Lemma}
\newtheorem{corollary}[theorem]{Corollary}

\newtheorem*{theoremintro}{Theorem}
\newtheorem*{propositionintro}{Proposition}

\theoremstyle{definition}
\newtheorem{definition}[theorem]{Definition}
\newtheorem{example}[theorem]{Example}
\newtheorem{remark}[theorem]{Remark}
\newtheorem*{exampleintro}{Example}

\newcommand{\sO}{\mathcal{O}}

\newcommand{\Spec}{\operatorname{Spec}}
\newcommand{\Frac}{\operatorname{Frac}}
\newcommand{\BDS}{\operatorname{BDS}}
\newcommand{\mbds}{\mu_{\mathrm{bds}}}
\newcommand{\mmds}{\mu_{\mathrm{mds}}}
\newcommand{\db}{\mathrm{D}^{b}_{\mathrm{coh}}}
\newcommand{\dq}{\mathrm{D}_{\mathrm{qc}}}
\newcommand{\dc}{\mathrm{D}}

\newcommand{\lvl}{\operatorname{level}}
\newcommand{\bl}{\operatorname{Bl}}
\newcommand{\cI}{\mathcal{I}}

\newcommand{\dm}{\mathrm{D}^{-}_{\mathrm{coh}}}
\newcommand{\Hom}{\operatorname{Hom}}
\newcommand{\Ext}{\operatorname{Ext}}

\newcommand{\colim}{\operatorname{colim}}
\newcommand{\sh}{\operatorname{sh}}
\newcommand{\Ann}{\operatorname{Ann}}
\newcommand{\tri}{\mathfrak{t}}
\newcommand{\tln}{\otimes^{\mathbf L}n}
\newcommand{\id}{\operatorname{id}}
\newcommand{\im}{\operatorname{im}}

\newcommand{\tensorl}{\otimes^{\mathbf{L}}}
\newcommand{\rH}{\operatorname{R}\mathcal{H}}
\newcommand{\fib}{\operatorname{fib}}
\newcommand{\bir}{\operatorname{Bir}}
\newcommand{\fm}{\mathfrak{m}}
\newcommand{\fp}{\mathfrak{p}}
\newcommand{\fq}{\mathfrak{q}}
\newcommand{\fc}{\mathfrak{c}}
\newcommand{\DD}{\mathbb{D}}

\newcommand{\bA}{\mathbb{A}}

\makeatletter
\@namedef{subjclassname@2020}{\textup{2020} Mathematics Subject Classification}
\makeatother

\title{Birational derived splinters and descendability}
\author{Silas Diembeck}

\hypersetup{hidelinks}

\address{Fakult\"at f\"ur Mathematik, Universit\"at Bielefeld, D-33501 Bielefeld, Germany
}
\email{sdiembeck4@math.uni-bielefeld.de}

\thanks{This research was funded by the Deutsche Forschungsgemeinschaft (DFG, German Research Foundation) -- Project-ID~491392403 -- TRR~358.}

\begin{document}

\begin{abstract}
    We prove that the invariant \(\mbds\) introduced by De Deyn, Lank, Manali Rahul, and Venkatesh does not increase along smooth morphisms of reduced Noetherian schemes and along regular homomorphisms of reduced Noetherian rings. In particular, birational derived splinters ascend along smooth morphisms and along regular homomorphisms of Noetherian rings, thus answering a question of Lyu. We express \(\mbds\) as the supremum of descendability indices of proper birational morphisms, and prove that it is finite for every quasi-excellent Noetherian scheme and for every Noetherian local ring. We show that \(\mbds\) of a reduced plane curve singularity equals its multiplicity, and we give a quasi-projective surface on which \(\mbds\) is not determined by its values at the local rings. Finally, we prove that a reduced Noetherian ring is a birational derived splinter if and only if every ideal equals its birational pre-closure.
\end{abstract}

\date{\today}
\maketitle

\tableofcontents
\section{Introduction}

A reduced Noetherian scheme \(X\) is called a \textit{birational derived splinter}, or BDS for short, if for every proper birational morphism \(f:Y\to X\), the natural map
\[
    \sO_X \longrightarrow Rf_*\sO_Y
\]
splits. Requiring the same splitting condition for every proper surjective morphism gives the notion of a \textit{derived splinter}. In characteristic zero, the birational derived splinter condition for schemes of finite type recovers the notion of rational singularities, see \cite[Proposition~3.5]{lyu2022propertiesbirationalderivedsplinters}. Moreover, for quasi-compact quasi-excellent \(\mathbb{Q}\)-schemes, derived splinters and birational derived splinters coincide, see \cite[Corollary~2.6]{dedeyn2026measuringbirationalderivedsplinters}. In positive and mixed characteristic, however, these notions do not agree.
\subsection{Ascent of the BDS property}
One question raised by Lyu is whether the birational derived splinter property ascends along regular homomorphisms of Noetherian rings, see \cite[Question~8.2]{lyu2022propertiesbirationalderivedsplinters}. The corresponding problem for splinters is solved if the source contains a field, see \cite[Theorem~1.1]{lyu2022permanencepropertiessplintersultrapower}. Moreover, Lyu partially answers the question for birational derived splinters. He proves that if \((S, \fm) \to (S', \fm')\) is a regular homomorphism of Noetherian local rings with \(\fm S'=\fm'\) and \(S\) is a BDS, then so is \(S'\) \cite[Theorem~6.4]{lyu2022propertiesbirationalderivedsplinters}, and he observes that, by Popescu's theorem, the general case reduces to ascent along smooth morphisms \cite[Corollary~4.6]{lyu2022propertiesbirationalderivedsplinters}. We prove that smooth ascent holds globally, and hence that regular ascent holds for rings. This answers \cite[Question~8.2]{lyu2022propertiesbirationalderivedsplinters} positively.
\begin{theoremintro}[Theorem~\ref{thm:smooth-ascent} and Corollary~\ref{cor:regular-ascent}]
Let \(f:Y \to X\) be a morphism of Noetherian schemes. Suppose that one of the following is satisfied:
\begin{enumerate}[(i)]
    \item \(f\) is smooth;
    \item \(f\) is regular, and both \(X\) and \(Y\) are affine.
\end{enumerate}
Then, if \(X\) is a birational derived splinter, so is \(Y\).
\end{theoremintro}

The key inputs for the proof are a flattening argument combined with a splitting criterion for proper birational morphisms with perfect pushforward, see \cite[Lemma~3.16]{LANK_2025}. Let us remark that smooth ascent for global derived splinters is false in general. Indeed, an elliptic curve over a field of positive characteristic is smooth over the base field, but it is not a derived splinter, see \cite[Example~2.11]{Bhatt_2012}.

Furthermore, Krah and Vial showed in \cite{Krah_2025} that derived splinters ascend along crepant morphisms and are invariant under strong \(\sO\)-equivalence. We show that the same holds for birational derived splinters (Proposition~\ref{prop:crepant-ascent} and Theorem~\ref{thm:O-equivalence}). In particular, if \(X\) and \(Y\) are \(D\)-equivalent normal Gorenstein projective varieties over a field such that \(K_X\) or \(-K_X\) is big, then \(X\) is a birational derived splinter if and only if \(Y\) is one (Corollary~\ref{cor:D-equivalence}).

\subsection{The invariant \(\mbds\) and descendability}
Our main object of study is the invariant \(\mbds\) introduced by De Deyn, Lank, Manali Rahul and Venkatesh in \cite{dedeyn2026measuringbirationalderivedsplinters}. It is defined as the supremum of generation levels,
\[
    \mbds(X) := \sup\{\lvl^{Rf_*\db(Y)}(\sO_X) \mid f:Y \to X \text{ is proper birational}\},
\]
and measures how far a scheme is from being a birational derived splinter. A reduced Noetherian scheme \(X\) is a birational derived splinter if and only if \(\mbds(X)=1\). Beyond this, \(\mbds\) distinguishes among singularities that are not birational derived splinters, and it controls quantitative statements. For instance, we show that \(\mbds\) of a reduced plane curve singularity is its Hilbert--Samuel multiplicity (Theorem~\ref{thm:plane-curve-multiplicity}), and that \(\mbds(A)\) bounds the exponent in a Briançon--Skoda type containment (Corollary~\ref{cor:skoda}). Building on \cite{Mathew_2017} (see also \cite{Aoki_2021, dedeyn2025descendingstronggenerationalgebraic}), the main idea of this paper is to identify the level with descendability indices. Let \(f:Y \to X\) be a qcqs morphism, and let \(I_f\) be the fiber of the unit \(u_f:\sO_X\to Rf_*\sO_Y\), so that we have a distinguished triangle
\[
    I_f \xrightarrow{\delta_f} \sO_X \xrightarrow{u_f} Rf_*\sO_Y \to I_f[1].
\]
We define \[e(f) := \min \{n \mid \delta_f^{\tln} = 0\},\] the \textit{least descendability index} of \(f\). Thus \(e(f)\) is the exponent of nilpotence of the algebra \(Rf_*\sO_Y\) in the sense of \cite[Definition~4.8]{Mathew_2017}, and \(e(f)<\infty\) if and only if \(Rf_*\sO_Y\) is descendable \cite[Proposition~4.7]{Mathew_2017}.

\begin{propositionintro}[Proposition~\ref{prop:genlevel}]
Let \(f:Y \to X\) be a proper surjective morphism of Noetherian schemes. Then, \(e(f) = \lvl^{Rf_*\db(Y)}(\sO_X)\). In particular, \[\mbds(X) = \sup\{e(f) \mid f:Y\to X \textnormal{ proper birational} \}.\]
\end{propositionintro}

This is a special case of \cite[Remark~4.10]{Mathew_2017}, combined with \cite[Lemma~3.8]{dey2025devissagegenerationderivedcategories}. The advantage of \(e(f)\) is that \(e(f)\leq n\) says that a single morphism vanishes, namely \(\delta_f^{\tln}\), whereas \(\sO_X\in\langle Rf_*\db(Y)\rangle_n\) only tells us that \(\sO_X\) can be built in \(n\) steps from objects of \(\db(Y)\). The level is preserved along flat pullback, but it is difficult to descend it along faithfully flat morphisms or out of filtered colimits. By contrast, the formation of \(R\mathcal{H}\text{om}_{}(I_f^{\tln},\sO_X)\) commutes with flat base change, since \(I_f^{\tln}\) is pseudo-coherent. Hence, on affine schemes, the vanishing of \(\delta_f^{\tln}\) descends along faithfully flat maps and can be checked locally. It is detected by the ideal \(\Ann(\delta_f^{\tln})\), which generalizes the trace ideal (Lemma~\ref{lemma:trace-ann}). In a filtered colimit it can be tested at a single bounded complex of finite free modules, hence at a finite stage (Theorem~\ref{thm:limitmu}). Moreover, the tensor powers of \(\delta_f\) directly bound products of elements of the birational pre-closure (Proposition~\ref{prop:biratideal}).

Properties of \(\mbds\) have been studied in \cite{dedeyn2026measuringbirationalderivedsplinters}, often under the additional assumption that the schemes admit a resolution of singularities. Making use of the characterization of \(\mbds\) as descendability indices, we remove this assumption from most of their results, and we add several new properties.

\subsection{Finiteness of \(\mbds\)}

We prove that \(\mbds\) is finite under general assumptions which, in contrast to \cite[Theorem 3.4]{dedeyn2026measuringbirationalderivedsplinters}, do not involve resolution of singularities.

\begin{theoremintro}[Theorem~\ref{thm:bds-model}, Theorem~\ref{theorem:finquasi} and Corollary~\ref{cor:local-finite}]
Let \(X\) be a Noetherian scheme. Suppose that
\begin{enumerate}[(i)]
    \item \(X\) is quasi-excellent, or
    \item there exists a proper birational morphism \(f:X'\to X\) with \(X'\) a birational derived splinter.
\end{enumerate}
Then, \(\mbds(X) < \infty\), and in the second case \(\mbds(X)=\lvl^{Rf_*\db(X')}(\sO_X)\). 
Moreover, we have \(\mbds(A)<\infty\) for every Noetherian local ring \(A\).

\end{theoremintro}

Quasi-excellence cannot be dropped. Indeed, in Example~\ref{ex:noethinfinitembds} we construct a Noetherian ring \(A\) with \(\mbds(A)=\infty\), although every local ring of \(A\) is excellent and therefore has finite \(\mbds\). By Theorem~\ref{theorem:finquasi}, such a ring cannot be quasi-excellent.

\subsection{Smooth and regular ascent for \(\mbds\)}
Furthermore, we show that smooth and regular ascent hold for \(\mbds\), just as in the birational derived splinter case.

\begin{theoremintro}[Theorem~\ref{thm:mu-smooth} and Theorem~\ref{thm:muregular}]
Let \(f:Y \to X\) be a morphism of reduced Noetherian schemes. Suppose that one of the following is satisfied:
\begin{enumerate}[(i)]
    \item \(f\) is smooth;
    \item \(f\) is regular, and both \(X\) and \(Y\) are affine.
\end{enumerate}
Then, \(\mbds(Y) \leq \mbds(X)\).
\end{theoremintro}

Note that the smooth case was already proven in \cite[Proposition~3.7]{dedeyn2026measuringbirationalderivedsplinters} under the additional hypothesis that \(X\) admits a resolution of singularities. The proof in the smooth case is very similar to the proof for birational derived splinters, and could be carried out without using descendability indices. For the regular case, however, the alternative viewpoint is crucial. Just as in the birational derived splinter case, we use Popescu's theorem, for which we need to show that \(\mbds\) behaves well under filtered colimits (Theorem~\ref{thm:limitmu}). This is where the vanishing of a single morphism, tested against a perfect complex, is essential.

\subsection{\(\mbds\) without resolution of singularities}
Using descendability, we also show that \(\mbds\) descends along faithfully flat homomorphisms of Noetherian rings (Theorem~\ref{thm:faithfullyflat}), along pure homomorphisms of reduced Noetherian rings that send nonzerodivisors to nonzerodivisors (Proposition~\ref{prop:pure-descent}), and along flat morphisms \(f:Y\to X\) for which \(\sO_X\to Rf_*\sO_Y\) splits (Corollary~\ref{cor:flatsplit}). It does not increase under localization (Lemma~\ref{lemma:loca}). On an affine scheme, it is the supremum of its values at the local rings (Proposition~\ref{prop:local-to-global}) and for a scheme over an affine base, it can be computed after localizing the base (Proposition~\ref{prop:affine-base}). For a reduced local ring \(A\) whose completion map is regular, we obtain \(\mbds(A)=\mbds(\hat{A})\) (Corollary~\ref{cor:completion}), and for a vector bundle \(\mathcal{E}\) of rank at least \(2\) on a reduced Noetherian scheme \(X\), we obtain \(\mbds(\mathbb{P}_X(\mathcal{E}))=\mbds(X)\) (Corollary~\ref{cor:mu-projective-bundle}). These results generalize \cite[Corollaries~3.5, 3.6 and~3.8 and Propositions~3.12 and~4.1]{dedeyn2026measuringbirationalderivedsplinters}. The affineness assumptions in Theorem~\ref{thm:faithfullyflat} and Proposition~\ref{prop:local-to-global} cannot be removed, see Example~\ref{ex:non-local} below.

\subsection{Field extensions and products}
Over a perfect field, \(\mbds\) is invariant under arbitrary field extensions.

\begin{theoremintro}[Proposition~\ref{prop:mu-field-extension} and Theorem~\ref{thm:bds-field-extension}]
Let \(X\) be a reduced scheme of finite type over a perfect field \(k\). For every field extension \(L/k\), we have \(\mbds(X_L)=\mbds(X)\). In particular, an arbitrary scheme \(X\) of finite type over \(k\) is a birational derived splinter if and only if \(X_L\) is one for some, or equivalently every, field extension \(L/k\).
\end{theoremintro}

This generalizes \cite[Proposition~4.3 and Theorem~4.4]{dedeyn2026measuringbirationalderivedsplinters} in two aspects. First, we remove the resolution of singularities assumption. Second, we prove that \(\mbds(X_L) = \mbds(X)\) for arbitrary field extensions; even under the resolution of singularities assumption, only \(\mbds(X_L) \leq \mbds(X)\) was known, with equality for finite extensions. Our proof of the inequality \(\mbds(X_L) \leq \mbds(X)\) relies on a spreading out argument and smooth ascent. For the reverse inequality, we use that \(\mbds\) descends along flat morphisms with split unit (Corollary~\ref{cor:flatsplit}), which relies on descendability.

Moreover, we give a bound on \(\mbds(X \times_k Y)\) without assuming that a resolution of singularities exists. For a scheme \(X\) of finite type over a perfect field \(k\), let \(\lambda(X)\) be the smallest value of \(e(p)\), where \(p:Z\to X\) runs over proper surjective morphisms from a regular scheme \(Z\) that map generic points to generic points. Such morphisms exist by Gabber's theorem \cite[Theorem~3.5]{AST_2014__363-364__167_0}. For every reduced Noetherian \(k\)-scheme \(Y\), we show that
\(
    \mbds(X\times_k Y)\leq\lambda(X)\,\mbds(Y)
\)
(Theorem~\ref{thm:mu-product}). One always has \(\mbds(X)\leq\lambda(X)\), with equality if \(X\) admits a resolution of singularities. In that case we recover the bound \(\mbds(X\times_k Y)\leq\mbds(X)\,\mbds(Y)\) of \cite[Theorem~4.6]{dedeyn2026measuringbirationalderivedsplinters}, without assuming that \(Y\) admits a resolution of singularities or that \(X\) and \(Y\) are proper. If \(X\) is a derived splinter, then \(\lambda(X)=1\), and we obtain \(\mbds(X\times_k Y)=\mbds(Y)\) (Corollary~\ref{cor:prodderivedsplinter}). In particular, the product of a derived splinter with a birational derived splinter is a birational derived splinter.

We also remove the properness assumption from the lower bound of \cite[Proposition~4.5]{dedeyn2026measuringbirationalderivedsplinters} (Proposition~\ref{prop:lowerboundprod}).

\subsection{\(\mbds\) in families}
For a fixed proper birational morphism \(f:Y\to X\), the vanishing of \(\delta_f^{\tln}\) is an open condition on \(X\), and we use this to prove that \(\mbds\) is upper semicontinuous in two cases. Let \(X\) be a Noetherian scheme. Then for every \(n\geq1\) the set \(\{x\in X\mid\mbds(\sO_{X,x})\leq n\}\) is open if \(X\) admits a proper birational morphism from a birational derived splinter, for example a resolution of singularities (Proposition~\ref{prop:resuppercont}), or if \(X=\Spec(A)\) for a Noetherian F-pure \(\mathbb{F}_p\)-algebra \(A\) that is F-finite or, more generally, satisfies the hypotheses of Proposition~\ref{prop:finiteann} (Theorem~\ref{thm:pureuppercont}). The second case relies on the observation that the ideals \(\Ann(\delta_f^{\tln})\) are uniformly F-compatible (Lemma~\ref{lemma:F-compatible}), which allows us to use the finiteness argument of Lyu \cite[Theorem~7.4]{lyu2022propertiesbirationalderivedsplinters}.

\subsection{Briançon--Skoda}
Building on recent results by Ma, McDonald, R.G., and Schwede \cite{ma2026briancconskodatheorempseudorationaldu}, who prove a Briançon--Skoda type containment for birational derived splinters, we demonstrate a connection to \(\mbds\). More precisely, they show that for an ideal \(J\) generated by \(r\) elements in a birational derived splinter \(A\), one has \(\overline{J^{r+k-1}} \subseteq J^k\) for every \(k\geq1\), see \cite[Theorem~3.12]{ma2026briancconskodatheorempseudorationaldu}. Additionally, they define the \textit{birational pre-closure} of an ideal \(J\) in a reduced Noetherian ring \(A\) as
\[
    J^{\bir}=\bigcup_{f}\ker\bigl(A\to H^0(A/J\tensorl Rf_*\sO_Y)\bigr),
\]
where \(f:Y\to\Spec(A)\) runs over all proper birational morphisms. They show that \(\overline{J^{r+k-1}}\subseteq(J^k)^{\bir}\) if \(J\) is generated by \(r\) elements, see \cite[Proposition~4.8]{ma2026briancconskodatheorempseudorationaldu}. Building on this, we prove the following.

\begin{theoremintro}[Proposition~\ref{prop:biratideal}, Corollary~\ref{cor:skoda} and Theorem~\ref{thm:bdspreclosureeq}]
Let \(A\) be a reduced Noetherian ring.
\begin{enumerate}[(i)]
    \item If \(\mbds(A) \leq N < \infty\), then \((J^{\bir})^N \subseteq J\) for every ideal \(J\subseteq A\). If moreover \(J\) is generated by \(r\) elements, then \((\overline{J^{r+k-1}})^N \subseteq J^k\) for every \(k \geq 1\).
    \item \(A\) is a birational derived splinter if and only if \(J^{\bir} = J\) for every ideal \(J\subseteq A\).
\end{enumerate}
\end{theoremintro}

By Theorem~\ref{theorem:finquasi} and Corollary~\ref{cor:local-finite}, part~(i) applies to every reduced quasi-excellent Noetherian ring and to every reduced Noetherian local ring. One can compare part~(ii) to the fact that a Noetherian domain \(A\) is a splinter if and only if every ideal \(J\) is plus-closed, i.e., \(J = J^+\), see \cite[Lemma~2.3.1]{datta2021permanencepropertiesderivedsplinters}. The smallest \(N\) such that \((J^{\bir})^N\subseteq J\) for every ideal \(J\), which we denote by \(\gamma_{\bir}(A)\), satisfies \(\gamma_{\bir}(A)\leq\mbds(A)\). Equality holds for reduced plane curve singularities over infinite fields (Corollary~\ref{cor:gamma-infinite}), but not in general (Example~\ref{ex:gammanotmu}, over \(\mathbb{F}_2\)).

\subsection{Examples}
Finally, we compute \(\mbds\) in several examples. Our first result computes \(\mbds\) for every reduced plane curve singularity.

\begin{theoremintro}[Theorem~\ref{thm:plane-curve-multiplicity}]
Let \(k\) be a field and \(0 \neq f \in (x,y)k[[x,y]]\). Suppose that \(A = k[[x,y]]/(f)\) is reduced, and write \(\fm = (x,y)A\). Then
\[
    \mbds(A) = \operatorname{ord}_{(x,y)}(f) = e_{\fm}(A),
\]
where \(e_\fm(A)\) denotes the Hilbert--Samuel multiplicity of \(A\).
\end{theoremintro}

For instance, the \(A_q\) singularities have \(\mbds=2\), and the \(D_q\), \(E_6\), \(E_7\) and \(E_8\) singularities have \(\mbds=3\) (Table~\ref{table}). Together with Proposition~\ref{prop:local-to-global} and Corollary~\ref{cor:completion}, this also computes \(\mbds\) for reduced affine plane curves over a field. The upper bound comes from an explicit filtration, by modules over the normalization, of a finite free extension of \(A\). The lower bound comes from Proposition~\ref{prop:biratideal}, applied to the ideal \((x)\).

The next example shows that \(\mbds\) is not determined by its values at the local rings.

\begin{exampleintro}[Example~\ref{ex:non-local}]
Let \(k\) be an algebraically closed field of characteristic \(2\), let \(\pi:E \to D\) be a connected finite étale double cover of smooth projective connected curves over \(k\), and put \(V = \pi_*\sO_E\). Let \(X = \Spec_D(\sO_D + tV[t])\), and denote by \(i:D \hookrightarrow X\) the closed immersion cut out by the positive-degree terms. Then, \(X\) is an integral quasi-projective surface with \(\mbds(X) = 3\), but
\[
    \mbds(\sO_{X,x}) =
    \begin{cases}
        2, & x \in D,\\
        1, & x \notin D.
    \end{cases}
\]
Moreover, \(\mbds(X \times_D E) = 2\).
\end{exampleintro}

Since \(X\times_D E\to X\) is finite étale and surjective, the example also shows that \(\mbds\) does not descend along faithfully flat morphisms of non-affine schemes (compare Theorem~\ref{thm:faithfullyflat}). In \cite[\S3.3]{dedeyn2026measuringbirationalderivedsplinters} it is noted that it is not known whether being a birational derived splinter is a stalk-local property for general schemes. Example~\ref{ex:non-local} shows that the analogous statement fails for the bound \(\mbds\leq 2\). Note that we do not know the answer for \(\mbds=1\), i.e., if BDS is a local property. 

\subsection*{Acknowledgements}
The author thanks his advisor, Charles Vial, for his guidance
and helpful discussions.

\section{Preliminaries}

\subsection{Birational derived splinters}

Before recalling the notion of a birational derived splinter, we make clear what we mean by a birational morphism.

\begin{definition}[See {\cite[\href{https://stacks.math.columbia.edu/tag/01RO}{Tag 01RO}]{stacks-project}}]
    Let \(X\) and \(Y\) be schemes with finitely many irreducible components. We say a morphism \(f:Y \to X\) is \textit{birational} if
    \begin{enumerate}[(i)]
        \item \(f\) induces a bijection on the set of generic points of \(X\) and \(Y\), and
        \item for every generic point \(\eta \in Y\), the morphism \(\sO_{X, f(\eta)} \to \sO_{Y, \eta}\) is an isomorphism.
    \end{enumerate}
\end{definition}

An important fact is that birational morphisms are stable under flat base change.

\begin{lemma}
    Let \(f:Y \to X\) be a birational morphism and \(g:X' \to X\) be a flat morphism. Assume that \(X,Y, X'\) and \(Y':=Y \times_X X'\) have finitely many irreducible components. Then, \(f':Y' \to X'\) is birational.
\end{lemma}
\begin{proof}
    We sketch the proof, details are left to the reader. 
    Let \(\xi \in X\) be a generic point of \(X\). Then, by \cite[\href{https://stacks.math.columbia.edu/tag/0BAB}{Tag 0BAB}]{stacks-project}, \(Y \times \Spec(\sO_{X,\xi}) \to \Spec(\sO_{X, \xi})\) is an isomorphism. Hence, \(Y' \times_X \Spec(\sO_{X, \xi}) \to X' \times_X \Spec(\sO_{X,\xi})\) is an isomorphism.
    Now, note that for any \(T \to X\), the morphism \(T \times_X \Spec(\sO_{X, \xi}) \to T\) is injective, its image is the points lying over \(\xi\) and it's an isomorphism on local rings. Thus, \(f'\) induces a bijection between the points of \(X'\) and \(Y'\) which lie over \(\xi\), and induces isomorphisms on their local rings.
    Note that since \(g\) is flat, every generic point of \(X'\) lies over a generic point of \(X\). Moreover, every generic point of \(Y'\) lies over a generic point of \(X\), since \(Y' \to Y\) is flat and \(Y \to X\) is birational.
    \end{proof}

\begin{definition}
A reduced Noetherian scheme \(X\) is a \emph{birational derived
splinter} (BDS) if, for every proper birational morphism
\(f:Y\to X\), the natural map
\[
    \sO_X\longrightarrow Rf_*\sO_Y
\]
splits in the derived category of \(\sO_X\)-modules.
\end{definition}

\begin{remark}
Note that we require \(X\) to be reduced, as in \cite{lyu2022propertiesbirationalderivedsplinters}. Unlike for derived splinters, this is not automatic. Indeed, take \(k = \mathbb{F}_p(t)\) and \(L = k(t^{1/p})\). Then, \(k\) and \(L\) are clearly birational derived splinters. Moreover, \(A=L \otimes_k L = L[\epsilon]/\epsilon^p\) is nonreduced. However, it satisfies the birational derived splinter property. Indeed, \(A\) is local Artinian. Thus, any proper birational morphism \(Y \to \Spec(A)\) is an isomorphism by \cite[\href{https://stacks.math.columbia.edu/tag/0BAB}{Tag~0BAB}]{stacks-project}.Note that there is a small imprecision in \cite{dedeyn2026measuringbirationalderivedsplinters}. Indeed, their definition of a birational derived splinter does not require reducedness. However, in \cite[Example 4.2]{dedeyn2026measuringbirationalderivedsplinters} they use exactly this example to show that birational derived splinters are not stable under products.
Additionally, the reducedness will be crucial for the smooth ascent proof. We will see that smooth ascent does not hold without that hypothesis, see Remark~\ref{smascent:nonreduced}.
\end{remark}

The following lemma, due to Bhatt, shows that perfectness of a proper birational pushforward provides an automatic splitting criterion. This will be essential in our smooth ascent proof.
\begin{lemma}[{\cite[Lemma~3.16]{LANK_2025}}]\label{lemma:perfsplit}
    Suppose \(f: Y \to X\) is a proper birational map of Noetherian schemes such that \( Rf_*\sO_Y\) has finite Tor dimension (or equivalently, is a perfect complex). Then the natural map \(\sO_X \to Rf_*\sO_Y\) splits.
\end{lemma}

\begin{remark}
    This is satisfied, for example, if \(X\) is regular.
\end{remark}

\subsection{Generation and levels}

We follow the notation used in \cite{dedeyn2026measuringbirationalderivedsplinters}. For this, let \(\mathcal{T}\) be a triangulated category. A \textit{strictly full} subcategory is a full subcategory which is closed under isomorphisms. A full subcategory is called \textit{thick} if it is a triangulated subcategory which is closed under direct summands. Let \(S\) be a collection of objects; then we define \(\operatorname{add}(S)\) as the smallest strictly full subcategory of \(\mathcal{T}\) that is closed under shifts, direct summands, and finite coproducts and contains \(S\). Then, we define

\[
\langle S\rangle_n :=
\begin{cases}
    \operatorname{add}(0)
    & n = 0, \\[4pt]
    \operatorname{add}(S)
    & n = 1, \\[4pt]
    \operatorname{add}\bigl(
        \{\operatorname{cone}\phi \mid
        \phi \in \operatorname{Hom}
        (\langle S\rangle_{n-1},\langle S\rangle_1)\}
    \bigr)
    & n > 1.
\end{cases}
\]

One has \(\langle S \rangle = \bigcup_{n \geq 0}\langle S\rangle_n\), where \(\langle S\rangle\) is the smallest thick subcategory of \(\mathcal{T}\) that contains \(S\). One defines the \textit{level} by
\[
\lvl^S(E) = \min\{n \ | \ E \in \langle S \rangle_n \}.
\]

\begin{definition}[{\cite[Definition~3.1]{dedeyn2026measuringbirationalderivedsplinters}}]
    Let \(X\) be a Noetherian scheme. We define
    \[
    \mbds(X) := \sup\{\lvl^{Rf_*\db(Y)}(\sO_X) \hspace{1mm} \vert \hspace{1mm} f:Y \to X \text{ is proper birational}\}.
    \]
\end{definition}

This definition is motivated by the following lemma.

\begin{lemma}[{\cite[Lemma~1.2]{dedeyn2026measuringbirationalderivedsplinters}}]
    Let \(f: Y \to X\) be a proper surjective morphism of Noetherian schemes. Then the
natural morphism \(\sO_X \to Rf_*\sO_Y\) splits if and only if \(\lvl^{Rf_*\db(Y)}(\sO_X) = 1\).
\end{lemma}

Thus, the level measures the failure of the natural map to split. In particular, a reduced Noetherian scheme \(X\) is a birational derived splinter if and only if \(\mbds(X) = 1\).

In fact, birational blowups form a sufficient testing class for the invariant.

\begin{proposition}[{\cite[Proposition~3.3]{dedeyn2026measuringbirationalderivedsplinters}}]
    Let \(X\) be a Noetherian scheme. Then \(\mbds(X)\) is the smallest \(N \in \mathbb{Z}^+ \cup \{\infty\}\) such that \(\sO_X \in \langle Rf_*\db(X')\rangle_N\) for all birational blowups \(f: X' \to X\).
\end{proposition}

Using blowups to calculate the invariant will let us generalize multiple statements from \cite{dedeyn2026measuringbirationalderivedsplinters}. In particular, it will be used in Proposition~\ref{prop:mu-field-extension} and Lemma~\ref{lemma:loca}.

\section{Ascent for birational derived splinters}

\subsection{Smooth and regular ascent}
\begin{theorem}\label{thm:smooth-ascent}
Let \(f:Y\to X\) be a smooth morphism between Noetherian schemes.
If \(X\) is a birational derived splinter, then so is \(Y\).
\end{theorem}

The idea of the proof is to use a flattening construction, similar to the proof of étale ascent in \cite[Theorem 5.1]{lyu2022propertiesbirationalderivedsplinters}. The difference is, however, that we will use Lemma~\ref{lemma:perfsplit} instead of showing that the produced map is an isomorphism.

\begin{proof}
Since \(X\) is a BDS, it is reduced. As \(f\) is smooth, it follows
that \(Y\) is reduced as well.
Let \(g:W\to Y\) be a proper birational morphism. By generic
flatness \cite[\href{https://stacks.math.columbia.edu/tag/052B}{Tag~052B}]{stacks-project}, applied to \(f\circ g\),
there is a dense open \(U\subseteq X\) such that
\(W_U\to U\) is flat and of finite presentation.
Applying flattening to \(\sO_W\)
\cite[\href{https://stacks.math.columbia.edu/tag/0815}{Tag~0815}]{stacks-project},
we obtain a \(U\)-admissible blowup
\(
    \pi:X'=\bl_E(X)\longrightarrow X\),
    \(
     E\cap U=\varnothing,
\)
such that the strict transform
\(
    \alpha:Z\hookrightarrow X'\times_X W
\)
is of finite presentation over \(X'\times_X W\) and flat over \(X'\).
Now, set
\(
    h=(\mathrm{id}_{X'}\times g)\circ\alpha.
\)

Then, we have the following commutative diagram, where both squares are cartesian

\begin{equation}\label{flatteningdiag}
\begin{tikzcd}[column sep=large, row sep=large]
Z
    \arrow[dr, "\alpha"]
    \arrow[ddr, bend right=35, "h"']
    & & \\
& X'\times_X W
    \arrow[r, "\psi"]
    \arrow[d, "\mathrm{id}_{X'}\times g"']
    & W
    \arrow[d, "g"] \\
& X'\times_X Y
    \arrow[r, "\beta"]
    \arrow[d, "\varphi"']
    & Y
    \arrow[d, "f"] \\
& X'
    \arrow[r, "\pi"']
    & X.
\end{tikzcd}
\end{equation}

The morphism \(\varphi\circ h\) is flat by construction and locally of
finite presentation. Thus, it is perfect by
\cite[\href{https://stacks.math.columbia.edu/tag/068A}{Tag~068A}]{stacks-project}.
Since, by base change, \(\varphi\) is smooth,
\cite[\href{https://stacks.math.columbia.edu/tag/068D}{Tag~068D}]{stacks-project}
then implies that \(h\) is perfect.
However, \(h\) is also proper. Indeed, \(\alpha\) is a closed immersion,
and \(\mathrm{id}_{X'}\times g\) is proper by base change. We now want to show that \(h\) is birational. For this, note that by
\cite[\href{https://stacks.math.columbia.edu/tag/0BAJ}{Tag 0BAJ}]{stacks-project}
there exists a dense open
\(\widetilde V\subseteq Y\) such that \(g\) restricts to an isomorphism
\(
    g|_V:V\xrightarrow{\sim}\widetilde V
\),
where \(V = g^{-1}(\widetilde{V})\). Note that \(V\) is clearly dense as well.

Set \(U':=\pi^{-1}(U)\). Since \(\pi\) is \(U\)-admissible,
the restriction \(U'\to U\) is an isomorphism. Moreover, \(U'\)
is dense in \(X'\) by
\cite[\href{https://stacks.math.columbia.edu/tag/0BFM}{Tag~0BFM}]{stacks-project}.

Now we show that
\(
    U'\times_X Y\subseteq X'\times_X Y
\)
is dense. Let \(A\subseteq X'\times_X Y\) be a nonempty open.
The morphism \(\varphi\) is smooth, hence open, so
\(\varphi(A)\) is a nonempty open of \(X'\).
It therefore meets \(U'\), and consequently
\(
    A\cap\varphi^{-1}(U')\neq\varnothing.
\)
This proves the required density, since
\(\varphi^{-1}(U')=U'\times_X Y\).

Using the canonical identification
\(
    U'\times_X Y\cong Y_U,
\)
we view \(Y_U\) as an open subscheme of \(X'\times_X Y\).
Let us now define
\(
    D:=\widetilde V\cap Y_U.
\)
Since \(\widetilde V\) is dense in \(Y\), \(D\) is dense
in \(Y_U\). As \(Y_U\) is dense in \(X'\times_X Y\), it follows
that \(D\) is dense in \(X'\times_X Y\).
Also, \(Y_U\neq\varnothing\), because \(Y\neq\varnothing\),
\(f\) is open, and \(U\) is dense in \(X\).  We claim that \(h\) induces an isomorphism
\(
    h|_{h^{-1}(D)}:h^{-1}(D)\xrightarrow{\sim}D
\)
and that \(h^{-1}(D)\) is dense in \(Z\).
Over \(U\), the strict transform agrees with the base change of \(W\), and \(h\) agrees with \(g\). Thus, \(
    h|_{h^{-1}(D)}:h^{-1}(D) \cong V \cap W_U\xrightarrow{\sim}D
\) is an isomorphism.

Moreover, \(h^{-1}(D)\) is dense in \(Z\). For this, note that \(
    Z\cong\bl_{(f\circ g)^{-1}(E)}(W).
\) Additionally, we know that \(W_U\) is dense in \(W\), and that the center is disjoint from \(W_U\). Hence, we can identify \(W_U\) with a dense open of \(Z\). Thus, \(h^{-1}(D)\) is dense as well.

We have shown that \(h\) is proper, birational, and perfect.
Since \(X'\times_X Y\) is Noetherian, it follows that
\(Rh_*\sO_Z\) is perfect (see, for example, \cite[\href{https://stacks.math.columbia.edu/tag/0B6G}{Tag 0B6G}]{stacks-project}). By Lemma~\ref{lemma:perfsplit},
the natural map
\(
    \sO_{X'\times_X Y}\longrightarrow Rh_*\sO_Z
\)
splits. Applying \(R\beta_*\), we obtain a splitting of
\(
    R\beta_*\sO_{X'\times_X Y}
    \longrightarrow R(\beta\circ h)_*\sO_Z.
\)

On the other hand, \(\pi:X'\to X\) is proper birational.
Since \(X\) is a BDS, the map
\(
    \sO_X\longrightarrow R\pi_*\sO_{X'}
\)
splits. The morphism \(f\) is flat, so flat base change yields
a splitting of
\(
    \sO_Y\longrightarrow R\beta_*\sO_{X'\times_X Y}.
\)

Finally, the natural maps form a commutative diagram
\[
\begin{tikzcd}[column sep=large, row sep=large]
\sO_Y
    \arrow[r]
    \arrow[d]
&
Rg_*\sO_W
    \arrow[r]
&
R(g\circ\psi\circ\alpha)_*\sO_Z
    \arrow[d, equal]
\\
R\beta_*\sO_{X'\times_X Y}
    \arrow[rr]
&&
R(\beta\circ h)_*\sO_Z.
\end{tikzcd}
\]
Both the left vertical map and the bottom horizontal map split,
so their composite admits a retraction. By commutativity, the
composite along the top row also admits a retraction.
Composing this retraction with the second arrow in the top row
gives a retraction of
\( 
    \sO_Y\longrightarrow Rg_*\sO_W.
\)
Since \(g\) was arbitrary, \(Y\) is a BDS.
\end{proof}

\begin{remark}\label{smascent:nonreduced}
    Suppose we had defined a birational derived splinter without assuming that it is reduced. Then the above no longer holds. Indeed, take \(A = k[\epsilon]/\epsilon^2\) and \(R = A[t]\). Then \(A\) is a birational derived splinter by \cite[\href{https://stacks.math.columbia.edu/tag/0BAB}{Tag~0BAB}]{stacks-project}. Thus, since \(R\) is smooth over \(A\), it would be a birational derived splinter. Now, define \(B = k[t,u]/u^2\) and \(R \to B, \hspace{1mm} \epsilon \mapsto tu, \hspace{1mm} t \mapsto t \). This map is clearly finite and an isomorphism after inverting \(t\). Since both rings have a unique minimal prime ideal, which \(t\) avoids, we see that the map is birational. Thus, \(R \to B\) would need to split in the derived category, which in turn gives us an \(R\)-module splitting. Let \(\varphi:B \to R\) be such a splitting. Then, \(\varphi(t) = t\) and \(\varphi(tu) = \epsilon\). However, since \(\varphi\) is \(R\)-linear, we have \(\epsilon = \varphi(tu) = t\varphi(u)\), which is a contradiction. Hence, \(R\) is not a birational derived splinter.
\end{remark}

Popescu's theorem and stability under direct limits turn smooth ascent into regular ascent for rings, as pointed out by Lyu \cite[Corollary 4.6]{lyu2022propertiesbirationalderivedsplinters}, thereby answering
\cite[Question 8.2]{lyu2022propertiesbirationalderivedsplinters}.

\begin{corollary}\label{cor:regular-ascent}
Let \(A\to B\) be a regular homomorphism of Noetherian rings.
If \(A\) is a BDS, then so is \(B\).
\end{corollary}

\begin{proof}
By Popescu's theorem \cite[\href{https://stacks.math.columbia.edu/tag/07GC}{Tag~07GC}]{stacks-project}, \(A \to B\) is a filtered colimit of smooth ring maps. The statement then follows from smooth ascent and \cite[Theorem~4.4]{lyu2022propertiesbirationalderivedsplinters}.
\end{proof}

Another consequence is that regular ascent and faithfully flat descent together identify the BDS loci.

\begin{definition}
    Let \(X\) be a Noetherian scheme. Then, the \textit{BDS locus} of \(X\) is defined as
\[
    \BDS(X):=
    \bigl\{x\in X\mid \sO_{X,x}\text{ is a BDS}\bigr\}.
\]
\end{definition}

\begin{corollary}\label{cor:bds-locus}
Let \(f:Y\to X\) be a regular morphism between Noetherian schemes.
Then
\[
    f^{-1}\bigl(\BDS(X)\bigr)=\BDS(Y).
    \]
\end{corollary}

\begin{proof}
The claim is local on both schemes, so we may assume that
\(X=\Spec(A)\) and \(Y=\Spec(B)\).
Let \(y\in Y\) correspond to \(\mathfrak q\subseteq B\), and let
\(x=f(y)\) correspond to \(\mathfrak p\subseteq A\).
The induced morphism
\(
    A_{\mathfrak p}\longrightarrow B_{\mathfrak q}
\)
is regular. By Corollary~\ref{cor:regular-ascent}, if
\(A_{\mathfrak p}\) is a BDS, then so is \(B_{\mathfrak q}\).
This proves
\(
    f^{-1}\bigl(\BDS(X)\bigr)\subseteq\BDS(Y).
\)
Conversely, suppose that \(B_{\mathfrak q}\) is a BDS.
The morphism \(A_{\mathfrak p}\to B_{\mathfrak q}\) is flat
and local, hence faithfully flat. Thus \(A_{\mathfrak p}\) is a
BDS by
\cite[Proposition~3.10]{lyu2022propertiesbirationalderivedsplinters},
which proves the reverse inclusion.
\end{proof}

\subsection{Crepant ascent and \(\sO\)-equivalence}\label{sect:crepant}
\begin{definition}
    A morphism of schemes \(f:Y\to X\) is said to be \textit{crepant} if it is proper, birational, and is such that \(f^{!}\sO_X \cong \sO_Y\).
\end{definition}

For the definition of the \textit{exceptional inverse image functor} \(f^{!}\) see \cite[§2.2]{Krah_2025}.

Krah and Vial proved in \cite[Proposition~5.11]{Krah_2025} that derived splinters ascend along crepant morphisms. Using the same strategy, we prove the same for birational derived splinters.

\begin{proposition}[see {\cite[Proposition~5.11]{Krah_2025}}]\label{prop:crepant-ascent}
    Let \(f:Y\to X\) be a crepant morphism between reduced
    Noetherian schemes. If \(X\) is a BDS, then so is \(Y\).
\end{proposition}

\begin{proof}
    Since \(X\) is a BDS, it is normal, so \(f_*\sO_Y=\sO_X\).
    We therefore identify \(H^0(X,\sO_X)\) with
    \(H^0(Y,\sO_Y)\) via the natural map.

    Fix an isomorphism \(\sO_Y\cong f^!\sO_X\). Composing its
    pushforward with the counit of the adjunction
    \(Rf_*\dashv f^!\) gives a morphism
    \(
        \tau:Rf_*\sO_Y\longrightarrow\sO_X.
    \)

    Let \(g:Z\to Y\) be a proper birational morphism. Since
    \(X\) is a BDS, the unit
    \(u_{fg}:\sO_X\to R(f\circ g)_*\sO_Z\) admits a retraction
    \(
        r:R(f\circ g)_*\sO_Z\longrightarrow\sO_X.
    \)

    Under adjunction and the chosen isomorphism, \(r\)
    corresponds to a morphism
    \(s:Rg_*\sO_Z\to\sO_Y\) satisfying
    \(r=\tau\circ Rf_*s\).

    We claim that \(s\circ u_g\) is an isomorphism. Set
    \(t:=s\circ u_g\), viewed as an element of
    \(H^0(Y,\sO_Y)=H^0(X,\sO_X)\). Using
    \(u_{fg}=Rf_*u_g\circ u_f\), we obtain
    \[
    \begin{aligned}
        1
        &=r\circ u_{fg}\\
        &=\tau\circ Rf_*s\circ Rf_*u_g\circ u_f\\
        &=\tau\circ Rf_*t\circ u_f\\
        &=(\tau\circ u_f)t
    \end{aligned}
    \]
    in \(H^0(X,\sO_X)\). Thus \(t\) is a unit, and
    \(t^{-1}s\) is a retraction of \(u_g\).
    Hence \(Y\) is a BDS.
\end{proof}

Lastly, we state the analogue of \cite[Theorem 12.15]{Krah_2025}.

\begin{definition}[{\cite[Definition 12.6]{Krah_2025}}]
    Let \(S\) be a Noetherian scheme, and let \(X\) and \(Y\) be schemes of finite type and separated over \(S\). One says that \(X\) and \(Y\) are strongly \(\sO\)-equivalent, if there exists a scheme \(Z\) over \(S\) and proper birational \(S\)-morphisms \(p:Z \to X\), \(q:Z \to Y\) such that \(p^{!}\sO_X \cong q^{!}\sO_Y\).
\end{definition}

\begin{theorem}[see {\cite[Theorem 12.15]{Krah_2025}}]\label{thm:O-equivalence}
    Let \(X\) and \(Y\) be proper varieties over a field. If \(X\) and \(Y\) are strongly \(\sO\)-equivalent, then \(X\) is a BDS if and only if \(Y\) is one.
\end{theorem}
\begin{proof}
    The proof is almost the same as in \cite{Krah_2025}, with one small change. For a proper birational morphism \(f:B \to Y\), one defines \(B'\) as a common refinement of the proper birational morphisms \(B \to Y\) and \(Z \to Y\).
\end{proof}

\begin{corollary}[see {\cite[Corollary 12.16]{Krah_2025}}]\label{cor:D-equivalence}
    Let \(X\) and \(Y\) be normal Gorenstein projective varieties over a field. Assume that \(K_X\) or \(-K_X\) is big. If \(X\) and \(Y\) are \(D\)-equivalent, then \(X\) is a BDS if and only if \(Y\) is a BDS.
\end{corollary}
\begin{proof}
    Just as in \cite{Krah_2025}. Note that BDS is equivalent to pseudo-rationality by \cite[Lemma 2.10]{dedeyn2026measuringbirationalderivedsplinters}.
\end{proof}

\section{Tensor nilpotence, faithfully flat descent and smooth ascent}

The invariant \(\mbds\) is defined using generation levels associated with proper birational morphisms. Studying this behaviour directly is quite difficult. To circumvent this, we express these levels as tensor-nilpotence exponents, which will enable us to study the behaviour of \(\mbds\) under composition, base change, faithfully flat maps, localization and more. 
Moreover, this connects \(\mbds\) to the descendability theory developed by Mathew\textendash{}Naumann\textendash{}Noel (see \cite{Mathew_2017})

We work in the standard stable symmetric monoidal enhancements of the derived categories. Fibers and filtered colimits are taken in these enhancements. Note that this will give us functoriality of fibers. 
A morphism is null-homotopic in this enhancement precisely when its image in the triangulated derived category is zero. 
Statements about splittings, levels,  Hom groups and vanishing of morphisms are taken in the ordinary derived categories.

Let \(f:Y \to X\) be a qcqs morphism, then the derived pushforward \(Rf_*\sO_Y\) is an algebra object of \(\dq(X)\), with unit morphism \(u_f\). We write \(I_f = \fib(u_f)\), and denote the resulting fiber sequence by 
\[
I_f\xrightarrow{\delta_f}\mathcal O_X
\xrightarrow{u_f}Rf_*\sO_Y
\longrightarrow I_f[1].
\]

\begin{definition}
    We define \(e(f) = \min\{n \ | \ \delta_f^{\tln} = 0\}\), with \(e(f) = \infty\) if no such integer exists.
\end{definition}

Recall that an algebra object is called \textit{descendable}, if the thick \(\otimes\)-ideal generated by it contains the unit object (see \cite[Definition 4.4]{Mathew_2017}). By \cite[Proposition 4.7]{Mathew_2017}, \(Rf_*\sO_Y\) is descendable if and only if \(e(f) < \infty\). In particular, \(e(f) = \exp_{Rf_*\sO_Y}(\sO_X)\) (see \cite[Definition 4.8]{Mathew_2017}). Equivalently, \(e(f)\) is the least descendability index of \(u_f\) in the notation of Bhatt--Scholze (see \cite[Definition 11.18]{bhatt2017projectivitywittvectoraffine}).

The next proposition now identifies this exponent with the generation level we care about.

\begin{proposition}[Comparison with generation level]\label{prop:genlevel}
Let \(f:Y \to X\) be a proper surjective morphism of Noetherian schemes. Then, \(e(f) = \lvl^{Rf_*\db(Y)}
(\sO_X)\). In particular, \(\mbds(X) = \sup\{e(f) \ | \ f:Y\to X \text{ proper birational} \}\).
\end{proposition}

\begin{proof}
    Applying \cite[Remark 4.10]{Mathew_2017} with \(\mathcal{C}\) the standard symmetric monoidal stable \(\infty\) enhancement of \(\dm(X)\) ,  \(A = Rf_*\sO_Y\) and \(M = \sO_X\) and then passing to the homotopy category leads to the following
    \[\sO_X \in \langle \mathcal{C} \otimes^{\mathbf{L}}Rf_*\sO_Y\rangle_n \iff \delta_f^{\otimes^{\mathbf L}n} = 0.\]
    Now, let \(F \in \dm(X)\), then by the projection formula, we get \(F \otimes^{\mathbf{L}}Rf_*\sO_Y = Rf_*Lf^*F\).
    Thus,  \[\sO_X \in \langle Rf_*Lf^*\dm(X)\rangle_n \iff \delta_f^{\otimes^{\mathbf L}n} = 0.\]
    
    Let us note that \(\langle Rf_*Lf^*\dm(X)\rangle_n = \langle Rf_*\dm(Y)\rangle_n\). Indeed, one inclusion is clear. For the other, let \(G \in \dm(Y)\). By adjunction, we see that the map \(Rf_*G \to Rf_*Lf^*Rf_*G \to Rf_*G\) is the identity. Thus, the other inclusion follows. Hence, \[\sO_X \in \langle Rf_*\dm(Y)\rangle_n \iff \delta_f^{\otimes^{\mathbf L}n} = 0.\]

    To conclude, one uses \cite[Lemma 3.8]{dey2025devissagegenerationderivedcategories}. \qedhere
    
\end{proof}

The use of descendability to bound generation levels goes back to Aoki \cite[Proposition 4.4]{Aoki_2021} (see also \cite[§6.2]{dedeyn2025descendingstronggenerationalgebraic}). Proposition \ref{prop:genlevel} records the exact equality in our setting, which follows from \cite[Remark 4.10]{Mathew_2017}. Also note that by \cite[Lemma 3.9]{dey2025devissagegenerationderivedcategories}, \(e(f)\) is finite for proper surjective \(f\).

Let us now state some basic properties of \(e(f)\), which will replace generation arguments in our proofs.
\begin{proposition}\label{prop:propertiese}
    Let \(f:Y \to X\) and \(h:Z \to Y\) be qcqs morphisms. Then,
    \begin{enumerate}[(i)]
        \item \(e(f) \leq e(fh)\);
        \item if \(g:T \to X\) is flat and \(T\) is Noetherian, then \(e(f_T) \leq e(f)\) and equality holds if \(\sO_X \to Rg_*\sO_T\) splits;
        \item \(e(fh) \leq e(f)e(h)\).
    \end{enumerate}
\end{proposition}

\begin{proof}
    \((i)\) follows by comparing unit triangles.
    The first claim of \((ii)\) is just flat base change. For the second one, note that adjunction and the splitting show that the map \(\Hom_{\dc(X)}(I_f^{^{\otimes^{\mathbf{L}}}n}, \sO_X) \to \Hom_{\dc(T)}(I_{f_T}^{^{\otimes^{\mathbf{L}}}n},\sO_T)\) is injective.

    To conclude, let us prove \((iii)\). We have a commutative diagram
        \[\begin{tikzcd}[column sep=large, row sep=large]
 Lf^*I_{fh}
    \arrow[r, "Lf^*\delta_{fh}"]
    \arrow[d, ""]
& \sO_Y
    \arrow[r, ""]
    \arrow[d, "\text{id}"]
& Lf^*R(fh)_*\sO_Z
    \arrow[d, ""]
\\
I_h \arrow[r, "\delta_h"]
& \sO_Y
    \arrow[r, ""]
&  Rh_*\sO_Z
\end{tikzcd}
\]
where the right morphism exists by adjunction. Thus, \(Lf^*\delta_{fh}^{{\otimes^{\mathbf{L}}}e(h)} = 0\), which corresponds to \(u_f \circ \delta_{fh}^{{\otimes^{\mathbf{L}}}e(h)} \) under adjunction. Hence, \(u_f \circ \delta_{fh}^{{\otimes^{\mathbf{L}}}e(h)} = 0\). Thus, after applying \(\Hom_{\dc(X)}(I_{fh}^{{\otimes^{\mathbf{L}}}e(h)},-)\) to the unit triangle of \(f\), we see that there exists a morphism \(a:I_{fh}^{{\otimes^{\mathbf{L}}}e(h)} \to I_f\), such that \(\delta_{fh}^{{\otimes^{\mathbf{L}}}e(h)} = \delta_f \circ a\). Thus, \(\delta_{fh}^{{\otimes^{\mathbf{L}}}e(h)e(f)} = 0\). \qedhere
    
\end{proof}

\begin{corollary}[Generalization of {\cite[Proposition 4.1]{dedeyn2026measuringbirationalderivedsplinters}}]
\label{cor:flatsplit}
    Let \(f:Y \to X\) be a flat morphism between Noetherian schemes, such that \(\sO_X \to Rf_*\sO_Y\) splits. Then, \(\mbds(X) \leq \mbds(Y)\).
\end{corollary}

\begin{proof}
    Let \(g:Z \to X\) be proper birational. By the previous proposition, we have \(e(g) = e(g_Y)\), thus the claim follows after taking the supremum.
\end{proof}

Let us now explain why \(\delta_f\) is the right generalization of the trace ideal. Indeed, one has \(\Ann(\delta_f) =  \tri(f)\). Recall the definition of the trace ideal.

\begin{definition}
    Let \(f:Y \to X\) be a proper surjective morphism. Then, the trace ideal \(\tri(f)\) is defined as \(\text{im}(\Hom_{\dc(X)}(Rf_*\sO_Y, \sO_X) \to \Hom_{\dc(X)}(\sO_X, \sO_X) = \sO_X(X))\).
\end{definition}

\begin{remark}
    One has \(\tri(f) = \sO_X(X)\) if and only if the natural map \(\sO_X \to Rf_*\sO_Y\) splits.
\end{remark}

\begin{lemma}\label{lemma:trace-ann}
    Let \(f:Y \to X\) be a proper surjective morphism of Noetherian schemes. Then, \(\Ann(\delta_f) = \tri(f)\).
\end{lemma}

\begin{proof}
    Note that we have an exact sequence \(\Hom_{\dc(X)}(Rf_*\sO_Y, \sO_X) \to \Hom_{\dc(X)}(\sO_X, \sO_X) \to \Hom_{\dc(X)}(I_f, \sO_X)\). Thus, the lemma follows.
\end{proof}

Using the nilpotence characterization, we can now prove that \(\mbds\) descends under faithfully flat morphisms of rings. 

\begin{theorem}\label{thm:faithfullyflat}
    Let \(\pi:A \to B\) be a faithfully flat morphism between Noetherian rings. Then, \(\mbds(A) \leq \mbds(B)\).
\end{theorem}
\begin{proof}
    Let \(f:Y \to \Spec(A)\) be a proper birational morphism. Then, by flat base change, \(g:Y_B \to \Spec(B)\) is proper birational as well. If \(\mbds(B) = \infty\), we are done. Thus, suppose that \(\sO_B \in \langle Rg_*\db(Y_B)\rangle_n\). This means that \(\delta_g^{\otimes^{\mathbf{L}}n} = 0.\)
    Let us consider the distinguished triangle 
    \[
I_f \xrightarrow{\delta_f} \sO_A \xrightarrow{u_A} Rf_*\sO_Y \longrightarrow I_f[1].
\]
Since \(\pi\) is flat and thus \(\pi^*\) is exact, this gives us a distinguished triangle in \(\dc(B)\)

\[
I_g \xrightarrow{\delta_g} \sO_B \xrightarrow{u_B} Rg_*\sO_{Y_B} \longrightarrow I_g[1].
\]

Note that this base-change identification is compatible with \(\delta_g\). Indeed, we defined \(\delta\) as the fiber of the unit. Thus, the naturality of the unit with flat base change yields the desired compatibility.

By assumption, we know that \(\delta_g^{\otimes^{\mathbf L}n} = 0\).  Furthermore, \cite[\href{https://stacks.math.columbia.edu/tag/0A6A}{Tag 0A6A}]{stacks-project} yields \(\Hom_{\dc(A)}(I_f^{\otimes^{\mathbf{L}}n},A) \otimes B \cong \Hom_{\dc(B)}(I_f^{\otimes^{\mathbf{L}}n} \otimes B, B)\). Thus, \(\delta_f^{\otimes^{\mathbf L}n} \otimes 1\) maps to zero. Since \(B\) is faithfully flat, this implies that \(\delta_f^{\otimes^{\mathbf L}n} = 0\), and we are done.
\end{proof}

Note that \cite[\href{https://stacks.math.columbia.edu/tag/0A6A}{Tag 0A6A}]{stacks-project} is crucial, since the faithfully flat pullback is not generally faithful on morphisms in the derived category. This statement was already known for BDS, as proven in \cite[Proposition 3.10]{lyu2022propertiesbirationalderivedsplinters}. Lyu proved this in the more general setting of pure morphisms. We will prove the same statement later on. For the proof we will need M-morphisms, and thus need to restrict ourselves to reduced schemes. In the faithfully flat case, no reducedness is needed, thus we state and prove it separately.

The construction to prove smooth ascent for BDS also controls the numerical invariant \(\mbds\).

\begin{theorem}[Generalization of {\cite[Proposition~3.7]{dedeyn2026measuringbirationalderivedsplinters}}]
\label{thm:mu-smooth}
Let \(f:Y\to X\) be a smooth morphism between Noetherian schemes,
and suppose that \(X\) is reduced. Then
\[
    \mbds(Y)\leq\mbds(X).
\]
\end{theorem}

\begin{proof}
If \(\mbds(X)=\infty\), there is nothing to prove.
Otherwise let \(g:W\to Y\) be a proper birational morphism. Applying the construction in the proof
of Theorem~\ref{thm:smooth-ascent}, we obtain
\eqref{flatteningdiag}. Write \(T:=X'\times_X Y\).
By Proposition \ref{prop:propertiese}, we have \(e(g) \leq e(g \circ \psi \circ \alpha) = e(\beta \circ h) \leq e(\beta)e(h)\).
Now, since \(\sO_T \to Rh_*\sO_Z\) splits, we have \(e(h) = 1\). Thus, \(e(g) \leq e(\beta)\). Now, \(\beta\) is the base change of \(\pi\) along the flat morphism \(f\). Thus, by Proposition \ref{prop:propertiese}, we get \(e(\beta) \leq e(\pi) \leq \mbds(X)\). Taking the supremum finishes the proof.
\qedhere
\end{proof}

\begin{corollary}[Generalization of {\cite[Corollary~3.8]{dedeyn2026measuringbirationalderivedsplinters}}]
\label{cor:mu-projective-bundle}
Let \(X\) be a reduced Noetherian scheme, and let \(\mathcal E\)
be a vector bundle of rank \(r+1\geq2\) on \(X\). Then
\[
    \mbds(X)=\mbds\bigl(\mathbb P_X(\mathcal E)\bigr).
\]
\end{corollary}

\begin{proof}
Write \(P:=\mathbb P_X(\mathcal E)\), and let \(\pi:P\to X\)
be the projection. Since \(\pi\) is smooth,
Theorem~\ref{thm:mu-smooth} gives \(\mbds(P)\leq\mbds(X)\).
It remains to prove the reverse inequality. The projective bundle cohomology calculation in \cite[III, Exercise~8.4]{hartshorne1977algebraic} gives a
canonical isomorphism
\(
    \sO_X\xrightarrow{\sim}R\pi_*\sO_P.
\)
Thus, the reverse inequality follows from Proposition~\ref{prop:propertiese}.
\qedhere
\end{proof}

\section{Localization and local-to-global bounds}

Localization can be tested using birational blowups. This enables us to remove the reducedness assumption, as well as the existence of a resolution of singularities, from \cite[Corollary~3.6]{dedeyn2026measuringbirationalderivedsplinters}.

\begin{lemma}[Generalization of {\cite[Corollary~3.6]{dedeyn2026measuringbirationalderivedsplinters}}]\label{lemma:loca}
    Let \(R\) be a Noetherian ring. Let \(S \subseteq R\) be a multiplicatively closed subset. Then, \(\mbds(S^{-1}R) \leq \mbds(R)\).
\end{lemma}

\begin{proof}
    We may check the value of \(\mbds\) at birational blowups. Thus, let \(I\) be an ideal of \(S^{-1}R\) such that the blowup \(\bl_{I}(S^{-1}R) \to \Spec(S^{-1}R)\) is birational. Let \(J\) be the contraction of \(I\). We claim that the blowup \(\bl_J(R) \to \Spec(R)\) is birational. Suppose not. Then there exists a minimal prime ideal \(\fp\) of \(R\) such that \(\fp \in V(J)\). Thus, \(I \subseteq S^{-1}R\fp\), but by birationality this means that \(S^{-1}R\fp = S^{-1}R\). Hence, \(\fp \cap S \neq \emptyset\). Let \(s \in \fp \cap S\). Then, \(s\) is nilpotent in the local Artinian ring \(R_\fp\), i.e., there exists \(x \notin \fp\) such that \(xs^n = 0\) in \(R\). But this means that \(x\) maps to zero in \(S^{-1}R\), hence \(x\) is an element of the contraction \(J\). This contradicts \(J \subseteq \fp\). Since localization is flat, we have a cartesian diagram
    \[
\begin{tikzcd}[column sep=large, row sep=large]
\bl_I(S^{-1}R)
    \arrow[r, "\pi'"]
    \arrow[d, "p'"']
& \Spec(S^{-1}R)
    \arrow[d, "p"] \\
\bl_J(R)
    \arrow[r, "\pi"']
& \Spec(R).
\end{tikzcd}
\]

By Proposition \ref{prop:propertiese}, we get \(e(\pi') \leq e(\pi)\) and we are done. \qedhere
\end{proof}

Actually, we can prove the following more general statement.

\begin{proposition}\label{prop:locageneral}
    Let \(f:X \to \Spec(R)\) be a morphism of schemes, with \(X\) Noetherian. Let \(S \subseteq R\) be a multiplicatively closed subset. Set \(X_S = X \times_R \Spec(S^{-1}R)\). Then, \(\mbds(X_S) \leq \mbds(X)\).
\end{proposition}

\begin{proof}
    The details are left to the reader, one reduces to the affine case and uses the same strategy as in the previous Lemma.
\end{proof}

\begin{proposition}
    Let \(X\) be a Noetherian scheme and \(U\) be an open subscheme of \(X\), then \(\mbds(U) \leq \mbds(X)\). In particular, \(\sup_{x \in X}\mbds(\sO_{X,x}) \leq \mbds(X)\).
\end{proposition}

\begin{proof}
    Let \(\pi:\bl_Z(U) \to U\) be a birational blowup, and \(W = \overline{Z}\) the closure of \(Z\) in \(X\). Note that \(W\) does not contain any generic point of \(X\). Indeed, let \(\eta_1,\dots,\eta_n\) be the generic points of \(Z\) inside of \(U\). Now, any point of \(W\) would lie in \(\overline{\{\eta_i\}}^X\) for some \(i\). If \(W\) contained a generic point of \(X\), it follows that it is already a generic point of \(Z\), hence a generic point of \(U\). This is a contradiction to \(\pi\) being birational. Now, set \(V = X\setminus W\). Note that \(U \cap V= U \setminus Z\), and thus by \cite[\href{https://stacks.math.columbia.edu/tag/080M}{Tag 080M}]{stacks-project} we can extend \(\pi\) to a \(V\)-admissible blowup \(\pi':\bl_{Z'}(X) \to X\), which restricts to \(\pi\). Moreover, it is birational, since \(V\) contains every generic point of \(X\). Then, \(e(\pi) \leq e(\pi')\) by Proposition \ref{prop:propertiese}. 
\end{proof}

\begin{proposition}[Generalization of {\cite[Proposition~3.12]{dedeyn2026measuringbirationalderivedsplinters}}]\label{prop:local-to-global}
    Let \(X=\Spec(R)\) where \(R\) is a Noetherian ring. Then, \(\mbds(X) = \sup_{p \in X}\{\mbds(\sO_{X,p})\}\).
\end{proposition}

\begin{proof}
     By Lemma~\ref{lemma:loca}, we have \(\mbds(X) \geq \sup_{p \in X}\{\mbds(\sO_{X,p})\}\). For the reverse inequality, let \(g: W \to X\) be proper birational, and let \(n := \sup_{p \in X}\{\mbds(\sO_{X,p})\}\). If \(n = \infty\), we are done. Otherwise, for every prime \(p\), \(g_p:W_p \to \Spec(R_p)\) stays proper birational and \(e(g_p) \leq n\). Note that by \cite[\href{https://stacks.math.columbia.edu/tag/0A6A}{Tag 0A6A}]{stacks-project} we have an isomorphism \(
    \Hom_{\dc(R)}(I_g^{{\tln}},R)_{\mathfrak p}
    \cong
    \Hom_{\dc(R_{\mathfrak p})}
    (I_{g_p}^{{\tln}},R_{\mathfrak p}).
\)
     Thus, \(\delta_g^{\tln}\) vanishes in the localization at every prime ideal. Hence  \(\delta_g^{\tln}\) is zero. Thus, \(e(g) \leq n\).
\end{proof}

Note that we do not have a local-to-global formula for non-affine schemes, as the following example shows.

\begin{example}[See Example \ref{ex:non-local}]
    Let \(\pi:E \to D\) be a connected finite étale double cover of smooth projective connected curves over an algebraically closed field \(k\) of characteristic 2. Put \(V = \pi_*\sO_E\), \(X = \Spec_D(\sO_D + tV[t])\) and denote by \(i:D \hookrightarrow X\) the closed immersion cut out by positive degree terms. Then, \(X\) is an integral quasi-projective surface with \(\mbds(X) = 3\), but
    \(\mbds(\sO_{X,x}) = \begin{cases}
    2, x \in D \\
    1, x \notin D.
    \end{cases}\)
    Moreover, \(\mbds(X \times_D E) = 2\).
\end{example}

However, we can bound \(\mbds\) by the local values.

\begin{proposition}\label{prop:affine-cover-bound}
    Let \(X\) be a Noetherian scheme with \(X = \bigcup^m_{i=1} U_i\), where the \(U_i\) are affine. Then, \(\max \mbds(U_i) \leq \mbds(X) \leq \sum \mbds(U_i) \leq m\max \mbds(U_i)\).
\end{proposition}
\begin{proof}
    The first inequality was proven above.
    If one of the \(\mbds(U_i)\) is \(\infty\), the statement is clear. Thus, suppose all \(n_i = \mbds(U_i)\) are finite. Set \(N = \sum n_i\) and \(r_i = N-\sum^{i-1}_{j=1}n_j\). Moreover, let \(f:Y \to X\) be a proper birational morphism. We will show that \(\delta_f^{\otimes^{\mathbf{L}}N}\) is zero in \(\dc(X)\). For this, set \(\varphi_i:I_f^{\otimes^{\mathbf{L}}r_i} = I_f^{\otimes^{\mathbf{L}}r_{i+1}} \otimes^{\mathbf{L}} I_f^{\otimes^{\mathbf{L}}n_i} \to I_f^{\otimes^{\mathbf{L}}r_{i+1}}\), defined as \(\id \otimes^{\mathbf{L}}\delta_f^{\otimes^{\mathbf{L}}n_i}\). Then, \(\delta_f^{\tensorl N} = \varphi_m \circ \dots \circ \varphi_1\). Also, note that \({\varphi_i}_{|U_i} = 0\) in \(\dc(U_i)\). Set \(Z_i =X\setminus U_i\), \(V_i = \bigcup^i_{j=1}U_j\), \(W_i = X \setminus V_i\), \(i_i:Z_i \to X\), \(j_i:U_i \to X\), \(h_i:W_i \to X\) and \(g_i:V_i \to X\). We will show that \(\varphi_i \circ \dots \circ \varphi_1\) factors over \(D_{W_i}(X)\). 
    For \(i=1\), note that \(I_f^{\tensorl N} \to I_f^{\tensorl r_2} \to R{j_1}_*j_1^*I_f^{\tensorl r_2}\) is zero. But we also have a distinguished triangle (see \cite[\href{https://stacks.math.columbia.edu/tag/0G72}{Tag 0G72}]{stacks-project})
    \[{i_1}_*\rH_{Z_1}(I_f^{\tensorl r_2}) \to I_f^{\tensorl r_2} \to R{j_1}_*j^*_1I_f^{\tensorl r_2} \to {i_1}_*\rH_{Z_1}(I_f^{\tensorl r_2})[1].\]
    Thus, \(\varphi_1\) factors over \({i_1}_*\rH_{Z_1}(I_f^{\tensorl r_2}) \in D_{W_1}(X)\). 
    Suppose it is proven for \(i\), i.e., \(\varphi_i \circ \dots \circ \varphi_1\) factors as
        \[
\begin{tikzcd}[column sep=large, row sep=large]
I_f^{\tensorl N}
    \arrow[r, ""]
    \arrow[d, ""]
& I_f^{\tensorl {r_{i+1}}}
 \\
{h_i}_*G \arrow[ru, ""].
\end{tikzcd}
\]
with \(G \in \dc(\sO_{X|_{W_i}})\). As for the case \(i=1\), we see that \(\varphi_{i+1}\) factors as

           \[
\begin{tikzcd}[column sep=large, row sep=large]
I_f^{\tensorl {r_{i+1}}}
    \arrow[r, ""]
    \arrow[d, ""]
& I_f^{\tensorl {r_{i+2}}}
 \\
{i_{i+1}}_*\rH_{Z_{i+1}}(I_f^{\tensorl {r_{i+2}}}) \arrow[ru, ""].
\end{tikzcd}
\]
Note that \({i_{i+1}}_*\rH_{Z_{i+1}}(I_f^{\tensorl {r_{i+2}}}) \in D_{Z_{i+1}}(X)\). Now, the following composition is zero
\[
{h_i}_*G \to {i_{i+1}}_*\rH_{Z_{i+1}}(I_f^{\tensorl r_{i+2}}) \to R{g_i}_*g_i^*{i_{i+1}}_*\rH_{Z_{i+1}}(I_f^{\tensorl r_{i+2}})
\]
since \(G\) is supported on \(W_i\). Thus, it factors as
\[
\begin{tikzcd}[column sep=large, row sep=large]
{h_i}_*G
    \arrow[r, ""]
    \arrow[d, ""]
& {i_{i+1}}_*\rH_{Z_{i+1}}(I_f^{\tensorl r_{i+2}})
 \\
{h_i}_*\rH_{W_i}({i_{i+1}}_*\rH_{Z_{i+1}}(I_f^{\tensorl r_{i+2}})) \arrow[ru, ""].
\end{tikzcd}
\]
Now, note that \({h_i}_*\rH_{W_i}({i_{i+1}}_*\rH_{Z_{i+1}}(I_f^{\tensorl r_{i+2}})) \in D_{W_{i+1}}(X)\). One can see this by looking at the distinguished triangle defining \({h_i}_*\rH_{W_i}({i_{i+1}}_*\rH_{Z_{i+1}}(I_f^{\tensorl r_{i+2}}))\) and restricting it to \(U_{i+1}\). 
The claim follows by induction. Hence, \(\delta_f^{\tensorl N} = \varphi_m \circ \dots \circ \varphi_1\) factors over \(D_{W_m}(\sO_X)\), but \(W_m = \emptyset\), thus, it is zero.
\end{proof}

While this does not give a local-to-global formula, it does tell us that finiteness of \(\mbds(X)\) can be checked on a finite affine open cover.

Moreover, we get a similar formula for faithfully flat morphisms of schemes.

\begin{proposition}
    Let \(f:Y \to X\) be a faithfully flat morphism of Noetherian schemes. Suppose we can cover \(X = \bigcup^m U_i\) with the \(U_i\) affine, then \(\mbds(X) \leq m\mbds(Y)\). In particular, if \(X\) is affine, then \(\mbds(X) \leq \mbds(Y)\). 
\end{proposition}
\begin{proof}
    By the previous proposition, we have \(\mbds(X) \leq m\max\mbds(U_i)\). Moreover, we have \(\mbds(Y_{U_i}) \leq \mbds(Y)\), thus we may assume that \(X\) is affine. Let \(x \in X\), then there exists a \(y \in Y\) such that \(f(y) = x\). The morphism \(\sO_{X,x} \to \sO_{Y,y}\) is faithfully flat, thus \(\mbds(\sO_{X,x}) \leq \mbds(\sO_{Y,y}) \leq \mbds(Y)\). Now, by local-to-global for affine schemes, we see that \(\mbds(X) \leq \mbds(Y)\).
\end{proof}

Note that global faithfully flat descent is wrong by Example \ref{ex:non-local}. However, the finiteness of \(\mbds\) descends along faithfully flat morphisms.

Finally, we do obtain an exact formula by localizing an affine base.
The following is the analogue of \cite[Lemma 7.3]{Krah_2025} (see also \cite[Lemma 6.6]{bhatt2022globallyregularvarietiesminimal}).

\begin{proposition}\label{prop:affine-base}
    Let \(g:X \to \Spec(R)\) be a morphism of schemes with \(X\) Noetherian. Then, \(\mbds(X) = \sup_{\fm \in \operatorname{MSpec}(R)}\mbds(X_{R_\fm})\). Moreover, \(\mbds(X) = \sup_{\fp \in \operatorname{Spec}(R)}\mbds(X_{R_\fp})\).
\end{proposition}
\begin{proof}
    If the right side is infinite, so is the left side by Proposition \ref{prop:locageneral}. Thus, we may assume that \(n =  \sup_{\fm \in \operatorname{MSpec}(R)}\mbds(X_{R_\fm}) < \infty\). Let \(f:Y \to X\) be proper birational, and denote by \(q:X_{R_\fm} \to X\). Let \(f_\fm\) be the base change of \(f\) by the flat morphism \(q\), hence \(f_\fm\) is proper birational. In particular, it follows that \(\delta_{f_\fm}^{\tln} = 0 \) in \(\dc(X_{R_\fm})\).
    Set \(E = R\mathcal{H}\!om_X(I_f^{\tln}, \sO_X)\). Note that \(E \in \dq(X)\) by \cite[\href{https://stacks.math.columbia.edu/tag/0A6H}{Tag 0A6H}]{stacks-project}. Moreover, we have a natural morphism \(q^*E \to R\mathcal{H}\!om_{X_{R_\fm}}(I_{f_\fm}^{\tln}, \sO_{X_{R_\fm}})\). To check that this is an isomorphism, we may restrict to affine opens, where the assertion follows from \cite[\href{https://stacks.math.columbia.edu/tag/0A6A}{Tag 0A6A}]{stacks-project}. Now, pass to global sections. Flat base change yields \(R\Gamma(X, E) \otimes_R R_\fm \cong R\Gamma(X_{R_\fm}, q^*E)\). Now, taking \(H^0\) gives
    \(\Hom_{\dc(X)}(I_f^{\tln}, \sO_X) \otimes_R R_\fm \cong \Hom_{\dc(X_{R_\fm})}(I_{f_\fm}^{\tln}, \sO_{X_{R_\fm}})\). Thus, \(\delta_f^{\tln}\) becomes zero after localizing at every maximal ideal, hence is zero. The claim follows after taking the supremum over all \(f\). 
    The statement follows from the fact that \(\mbds(X_{R_\fp}) \leq \mbds(X)\).
\end{proof}

\section{Filtered colimits, regular ascent and pure descent}

Popescu's theorem reduces regular ascent of rings to smooth ascent and good behaviour under filtered colimits. For this, we use \textit{M-morphisms} as a testing class.

\subsection{M-morphisms}

These morphisms are supposed to be a replacement for proper birational morphisms, with the goal of behaving better under limits and base change. Indeed, Lyu proved that a Noetherian ring is a BDS if and only if it is an MDS (see \cite[Lemma 3.4]{lyu2022propertiesbirationalderivedsplinters}).

\begin{definition}[{\cite[Definition 2.5]{lyu2022propertiesbirationalderivedsplinters}}]
Let \(A\) be a ring and \(f:Y \to \Spec(A)\) be a morphism of schemes. We say that \(f\) is an M-morphism if it is proper, of finite presen-
tation, and for \(K\) the total ring of fractions of \(A_{\text{red}}\), the base change to \(\Spec(K)\) is an isomorphism.
\end{definition}

\begin{definition}[{\cite[Definition 3.1]{lyu2022propertiesbirationalderivedsplinters}}]
A ring \(A\) is called an MDS if for every M-morphism \(f:Y \to \Spec(A)\), the map \(\sO_A \to Rf_*\sO_Y\) splits in \(\dc(A)\).
\end{definition}

Clearly, a proper birational morphism is an M-morphism. However, one has the following converse.

\begin{lemma}[{\cite[Lemma 2.11]{lyu2022propertiesbirationalderivedsplinters}}]
    Let \(A\) be a Noetherian reduced ring, \(f:Y \to \Spec(A)\) an M-morphism. Then, there exists a reduced closed subscheme \(Z\) of \(Y\) such that \(Z \to \Spec(A)\) is birational.
\end{lemma}

This lemma immediately proves the following proposition.

\begin{proposition}
    Let \(A\) be a reduced Noetherian ring. Define
    \[
    \mmds(A) := \sup\{\lvl^{Rf_*\db(Y)}(A) \hspace{1mm} \vert \hspace{1mm} f:Y \to \Spec(A)\text{ is an M-morphism}\}.
    \] Then, \(\mbds(A) = \mmds(A).\)
\end{proposition}
Thus, we can compute \(\mbds\) using M-morphisms. Let us now mention the promised results on limits and base-change for M-morphisms. The following is a slightly different version of \cite[Lemma 2.9]{lyu2022propertiesbirationalderivedsplinters}.
\begin{lemma}[{\cite[Lemma 2.9]{lyu2022propertiesbirationalderivedsplinters}}]\label{lemma:bcmmorphs}
    Let \(A\) be a Noetherian reduced ring and \(f:Y \to \Spec(A)\) a proper surjective morphism of finite presentation. If there exists a (nonzero) \(A\)-algebra \(B\) such that for every minimal prime ideal \(\fp\) of \(A\), there exists a minimal prime ideal \(\fq\) of \(B\) such that \(\fp \subseteq A \cap \fq\), and such that \(f_B:Y_B \to \Spec(B)\) is an M-morphism, then \(f\) is an M-morphism.
\end{lemma}
\begin{proof}
  The proof proceeds componentwise on the components of the total fraction ring of \(A\), and is very similar to the proof of \cite[Lemma 2.9]{lyu2022propertiesbirationalderivedsplinters}.
\end{proof}

\begin{lemma}[{\cite[Corollary 2.10]{lyu2022propertiesbirationalderivedsplinters}}]\label{lemma:limitdescent}
Let \((A_i)_i\) be a direct system of reduced Noetherian rings and let
\(A = \colim_i A_i\). Assume that for all \(i\) large enough, and every minimal prime ideal \(\fp\) of \(A_i\), there exists a minimal prime \(\fq\) in \(A\), such that \(\fp \subseteq \fq \cap A_i\). Let \(f: Y \to \Spec(A)\) be an M-morphism. Then there
exists an index \(i\) and an M-morphism \(f_i : Y_i \to \Spec(A_i)\) whose base
change to \(A\) is \(f\).
\end{lemma}

\begin{lemma}[{\cite[Lemma 2.6]{lyu2022propertiesbirationalderivedsplinters}}]
 Let \(A \to B\) be a ring morphism and \(f:Y \to \Spec(A)\) an M-morphism. Assume that every nonzerodivisor of \(A_{\text{red}}\) is mapped to a nonzerodivisor
of \(B_{\text{red}}\). Then the base change of \(f\) to \(B\) is an M-morphism.
\end{lemma}

\subsection{Filtered colimits and regular ascent}

Lyu proves in \cite{lyu2022propertiesbirationalderivedsplinters} that birational derived splinters are stable under limits. A natural question is whether this property also holds for the invariant \(\mbds\). As it turns out, it does.

\begin{theorem}\label{thm:limitmu}
Let \((S_i)_i\) be a direct system of reduced Noetherian rings. Suppose that \(S\) is its colimit, and that \(S\) is Noetherian. Furthermore, suppose that for all large enough \(i\), we have that for every minimal prime ideal \(\fp\) of \(S_i\), there exists a minimal prime ideal \(\fq\) of \(S\), such that \(\fp \subseteq \fq \cap S_i\). Then, \(\mbds(S) \leq \sup \mbds(S_i)\).
\end{theorem}

\begin{remark}
    The assumptions are clearly satisfied if the \(S_i\) are integral domains. Moreover, since the problem is local, it is enough if all local rings are integral domains.
\end{remark}

Before we can prove Theorem \ref{thm:limitmu}, we need the following technical lemma.

\begin{lemma}\label{lemma:perfinj}
    Let \(A\) be a Noetherian ring, and let \(M \in \dm(A)\). Then, there exists a bounded complex of finite free modules \(K \in \db(A)\) and a morphism \(K \to M\), such that the induced map \(\Hom_{\dc(A)}(M,P) \to \Hom_{\dc(A)}(K,P)\) is injective for every \(P \in D^{\geq 0}(A)\).
\end{lemma}

\begin{proof}
    By \cite[\href{https://stacks.math.columbia.edu/tag/064Q}{Tag 064Q}]{stacks-project}, for every \(m \in \mathbb{Z}\), there exists a bounded complex \(K_m \in \db(A)\) of finite free modules and a morphism \(\alpha_m:K_m \to M\), such that \(H^i(\alpha_m)\) is an isomorphism for \(i > m\) and \(H^m(\alpha_m)\) is surjective. 
    Note that we have a distinguished triangle \(K_m \to M \to C \to K_m[1]\). By the long exact sequence of cohomology and the definition of \(K_m\), we see that \(H^i(C) = 0\) for \(i \geq m\). After choosing some \(m \leq 0\), we see by the t-structure that \(\Hom_{\dc(A)}(C,P) = 0\), thus the injectivity follows by the Hom sequence.
\end{proof}

\begin{proof}[Proof of Theorem \ref{thm:limitmu}]
    Suppose that \(\sup \mbds(S_i) = n\) and let \(f:Y \to \Spec(S)\) be an M-morphism. Then, by Lemma \ref{lemma:limitdescent}, there exists \(i_0\) and \(f_{i_0}:Y_{i_0} \to \Spec(S_{i_0})\) such that its base change to \(S\) is \(f\) and it is an M-morphism. For \(i \geq i_0\), define \(f_i:Y_i \to \Spec(S_i)\) its base change. By Lemma \ref{lemma:bcmmorphs}, this is an M-morphism. Note that we have a distinguished triangle
    \[I_{f_i} \to S_i \to R{f_i}_*\sO_{Y_i} \to I_{f_i}[1]\] in \(\dc(S_i)\). Hence, we get the distinguished triangle  \[I_{f_i} \otimes^{\mathbf{L}}_{S_i} S\to S \to R{f_i}_*\sO_{Y_i} \otimes^{\mathbf{L}}_{S_i} S \to (I_{f_i} \otimes^{\mathbf{L}}_{S_i} S)[1]\] in \(\dc(S)\). For \(i \leq j\), we have a commutative diagram 
  \[  \begin{tikzcd}
S
    \arrow[r, ""]
    \arrow[d, ""]
&  R{f_i}_*\sO_{Y_i} \otimes^{\mathbf{L}}_{S_i} S
    \arrow[d, ""]
\\
S
    \arrow[r, ""]
&  R{f_j}_*\sO_{Y_j} \otimes^{\mathbf{L}}_{S_j} S.
\end{tikzcd}
\]
While TR3 would give us a morphism \(I_{f_i} \otimes^{\mathbf{L}}_{S_i} S \to I_{f_j} \otimes^{\mathbf{L}}_{S_j} S\), this need not be canonical. However, we defined \(I_{f_i}\) as the fiber of \(S_i \to R{f_i}_*\sO_{Y_i}\). Thus, by functoriality, we get a canonical morphism, which is compatible with \(\delta_{f_i}\). Moreover, this gives us a direct system and it makes sense to talk about \(\colim_i(I_{f_i} \otimes^{\mathbf{L}}_{S_i} S)\). Note that by \cite[Remark 4.3]{lyu2022propertiesbirationalderivedsplinters} the canonical colimit comparison morphism is an isomorphism, i.e., one has \(\colim_i(R{f_i}_*\sO_{Y_i} \otimes^{\mathbf{L}}_{S_i} S) \cong Rf_*\sO_Y\). Moreover, this is compatible with the unit morphisms, as follows from the Čech-complex computation. Thus, we have the following commutative diagram

\[\begin{tikzcd}[column sep=10em, row sep=5em]
  \colim_i(I_{f_i} \tensorl_{S_i} S)
    \arrow[r, "\colim_i(\delta_{f_i} \tensorl_{S_i} \text{id}_S)"]
    \arrow[d, dotted]
& S
    \arrow[r, ""]
    \arrow[d, ""]
& \colim_i(R{f_i}_*\sO_{Y_i} \tensorl_{S_i} S)
    \arrow[d, ""]
\\
I_f \arrow[r, "\delta_f"]
& S
    \arrow[r, ""]
&  R{f}_*\sO_{Y}.
\end{tikzcd}
\]
The dotted arrow exists and is an isomorphism. Indeed, this follows from the fact that filtered colimits are exact and by the functoriality of the fiber. Moreover, since we have a directed system, we have \(\colim_i\bigl((I_{f_i} \tensorl_{S_i} S)^{\otimes^{^{\mathbf{L}}n}}\bigr) = \bigl(\colim_i(I_{f_i} \tensorl_{S_i} S)\bigr)^{{\tensorl}n}\) with all required compatibility. Thus, we may identify \(\delta_f^{\tensorl n}\) with the colimit of the \(\delta_{f_i}^{\otimes^{^{\mathbf{L}}n}} \tensorl \text{id}_S\). Let \(g:K \to I_f^{\otimes^{^{\mathbf{L}}n}}\) as in Lemma \ref{lemma:perfinj}. To show that \(\delta_f^{\tensorl n}\) is zero, it is then enough to show that \(\delta_f^{\tensorl n} \circ g\) is zero. Now, note that \(g \in \Hom_{\dc(S)}(K, I_f^{\tensorl n}) = \Hom_{\dc(S)}(K, \colim_i(I_{f_i}^{\tensorl n} \tensorl_{S_i} S))\). Since \(K\) is perfect, hence compact, we have \(\Hom_{\dc(S)}(K, \colim_i(I_{f_i}^{\otimes^{^{\mathbf{L}}n}} \tensorl_{S_i} S)) = \colim_i \Hom_{\dc(S)}(K, I_{f_i}^{\tensorl n} \tensorl_{S_i} S)\). Thus, there exists an \(i\) and \(g_i \in \Hom_{\dc(S)}(K, I_{f_i}^{\tensorl n} \otimes^{\mathbf{L}} S)\) such that \(g = \varphi_i \circ g_i\), where \(\varphi_i: I_{f_i}^{\otimes^{^{\mathbf{L}}n}} \tensorl_{S_i} S \to I_f^{\tensorl n}\) is the map from the colimit. Hence, \(\delta_f^{\tensorl n} \circ g = \delta_f^{\tensorl n} \circ \varphi_i \circ g_i = (\delta_{f_i}^{\tensorl n} \tensorl \text{id}_S) \circ g_i = 0 \). By injectivity, \(\delta_f^{\tensorl n} = 0\), and we are done.
\end{proof}

Finally, we can prove the following.

\begin{theorem}\label{thm:muregular}
    Let \(f:A \to B\) be a regular morphism of reduced Noetherian rings. Then, \(\mbds(B) \leq \mbds(A)\).
\end{theorem}

\begin{proof}
    By Popescu's theorem, we may write \(B\) as the direct limit of smooth \(A\)-algebras, i.e., \(B = \colim_i C_i\), with \(A \to C_i\) smooth. Since this statement is local on \(B\), we may assume that all rings and morphisms are local. To conclude, we just need to show that the assumptions of Theorem \ref{thm:limitmu} are satisfied. But this follows from the following lemma.
\end{proof}

\begin{lemma}
    Let \[
\begin{tikzcd}[column sep=large, row sep=large]
A
    \arrow[r, "f"]
    \arrow[d, "g"]
& B
\\
C  \arrow[ur, "h"]
\end{tikzcd}
\] be a commutative diagram of local rings and local ring morphisms. Suppose that \(g\) is (the localization of a) smooth morphism and that \(f\) is faithfully flat. Then, for every minimal prime ideal \(\fp\) of \(C\), there exists a minimal prime ideal \(\fq\) of \(B\) such that \(\fp \subseteq \fq \cap C\).
\end{lemma}

\begin{proof}

Note that we have a commutative diagram of strict henselizations (after choosing compatible separable closures of the residue fields)

\[
\begin{tikzcd}[column sep=large, row sep=large]
A^{\sh}
    \arrow[r, "f^{\sh}"]
    \arrow[d, "g^{\sh}"]
& B^{\sh}
\\
C^{\sh}  \arrow[ur, "h^{\sh}"].
\end{tikzcd}
\] 

Note that \(f^{\sh}\) is still faithfully flat. Moreover, by \cite[\href{https://stacks.math.columbia.edu/tag/0DQ1}{Tag 0DQ1}]{stacks-project} the map \(\text{Min}(C^{\sh}) \to \text{Min}(A^{\sh})\) is bijective. Moreover, since \(f^{\sh}\) is faithfully flat, \(\text{Min}(B^{\sh}) \to \text{Min}(A^{\sh})\) is surjective. Now, choose \(\fp \in \text{Min}(C^{\sh})\). Then, there exists a minimal prime \(\fq \in\text{Min}(B^{\sh}) \) such that \({f^{\sh}}^{-1}(\fq) = {g^{\sh}}^{-1}(\fp)\). We now claim that \(\fp \subseteq \fq \cap C^{\sh}\). Indeed, we have \({g^{\sh}}^{-1}({h^{\sh}}^{-1}(\fq)) = {g^{\sh}}^{-1}(\fp)\). Now, let \(p_1\) be a minimal prime inside of  \({h^{\sh}}^{-1}(\fq)\). Then, \({g^{\sh}}^{-1}(\fp_1) = {g^{\sh}}^{-1}(\fp)\) and hence \(\fp_1 = \fp\). Thus, for every minimal prime \(\fp\) of \(C^{\sh}\), there exists a minimal prime \(\fq\) of \(B^{\sh}\) such that \(\fp \subseteq \fq \cap C^{\sh}\). To conclude, choose a minimal prime \(\tilde{\fp}\) of \(C\), and denote by \(\fp\) a minimal prime of \(C^{\sh}\) lying over it. Then, there exists a minimal prime \(\fq\) of \(B^{\sh}\) such that \(\fp \subseteq C^{\sh} \cap \fq\). Denote by \(\tilde{\fq}\) its contraction to \(B\), which is minimal. Then, \(\tilde{\fp} \subseteq C \cap \tilde{\fq}\).
\qedhere
\end{proof}

\begin{corollary}[Generalization of {\cite[Corollary 3.5]{dedeyn2026measuringbirationalderivedsplinters}}]\label{cor:completion}
    Let \((A,\fm)\) be a reduced local Noetherian ring, whose completion map \(A \to \hat{A}\) is regular. Then, \(\mbds(A) = \mbds(\hat{A})\).
    In particular, this holds for reduced quasi-excellent local rings.
\end{corollary}

\begin{proof}
    \(\mbds(A) \leq \mbds(\hat{A})\) follows from Theorem \ref{thm:faithfullyflat}. The other direction follows from regular ascent.
\end{proof}

\subsection{Pure descent}

\begin{proposition}\label{prop:pure-descent}
    Let \(A \to B\) be a pure morphism of reduced Noetherian rings, which sends nonzerodivisors to nonzerodivisors. Then, \(\mbds(A) \leq \mbds(B)\).
\end{proposition}

\begin{remark}
    This is the analogue of \cite[Proposition 3.10]{lyu2022propertiesbirationalderivedsplinters}. One could have proven it in a similar way as Lyu, but we present a different strategy.
\end{remark}

\begin{proof}
    Suppose \(n = \mbds(B)\).
    Let \(f:Y \to \Spec(A)\) be an M-morphism, then \(g:Y_B \to \Spec(B)\) is an M-morphism. We have \(\delta_g^{\otimes^{^{\mathbf{L}}n}} = 0\) in \(\dc(B)\). Moreover, we have a commutative diagram (where the left vertical morphism exists by TR3)
    \[\begin{tikzcd}[column sep=large, row sep=large]
 I_f \otimes^{\mathbf{L}}_A B
    \arrow[r, "\delta_f \otimes^{\mathbf{L}}_A \text{id}_B"]
    \arrow[d, ""]
& B
    \arrow[r, ""]
    \arrow[d, "\text{id}"]
& Rf_*\sO_Y \otimes^{\mathbf{L}}_A B
    \arrow[d, ""]
\\
I_g \arrow[r, "\delta_g"]
& B
    \arrow[r, ""]
&  R{g}_*\sO_{Y_B}.
\end{tikzcd}
\]

Thus, since \(\delta_g^{\otimes^{^{\mathbf{L}}n}} = 0\), we have \(\delta_f^{\otimes^{^{\mathbf{L}}n}} \otimes^{\mathbf{L}}_A \text{id}_B = 0\). If we show that \(\Hom_{\dc(A)}(I_f^{\otimes^{^{\mathbf{L}}n}}, A) \to \Hom_{\dc(B)}(I_f^{\otimes^{^{\mathbf{L}}n}} \otimes^{\mathbf{L}}_A B, B)\) is injective, we are done. Note that by tensor-hom adjunction, one has \(\Hom_{\dc(B)}(I_f^{\otimes^{^{\mathbf{L}}n}} \otimes^{\mathbf{L}}_A B, B) = \Hom_{\dc(A)}(I_f^{\otimes^{^{\mathbf{L}}n}}, B)\). Now, by Lemma \ref{lemma:perfinj}, there exists a bounded complex of finite free modules \(K\) with a morphism \(K \to I_f^{\otimes^{^{\mathbf{L}}n}} \), such that \(\Hom_{\dc(A)}(I_f^{\otimes^{^{\mathbf{L}}n}}, A) \to \Hom_{\dc(A)}(K, A) \) and \(\Hom_{\dc(A)}(I_f^{\otimes^{^{\mathbf{L}}n}}, B) \to \Hom_{\dc(A)}(K, B) \) are injective. Thus, it is enough to show that \(\Hom_{\dc(A)}(K, A) \to \Hom_{\dc(A)}(K, B)\) is injective. For this, note that we have a short exact sequence of \(A\)-modules \(0 \to A \to B \to C \to 0\), which then gives us a distinguished triangle \(A \to B \to C \to A[1]\) in \(\dc(A)\). Thus, by the Hom sequence, it is enough to show that \(\Hom_{\dc(A)}(K, B[-1]) \to \Hom_{\dc(A)}(K, C[-1])\) is surjective. Note that by \cite[\href{https://stacks.math.columbia.edu/tag/064B}{Tag 064B}]{stacks-project}, we have \(\Hom_{\dc(A)}(K, B[-1]) = \Hom_{K(A)}(K, B[-1])\) as well as \(\Hom_{\dc(A)}(K, C[-1]) = \Hom_{K(A)}(K, C[-1])\). Thus, a morphism \(\varphi \in \Hom_{\dc(A)}(K, C[-1]) \) is represented by a cochain morphism.

 \[\begin{tikzcd}[column sep=large, row sep=large]
 K^0
    \arrow[d, "\varphi^0"]
    \arrow[r, "d^0_K"]
& K^1
    \arrow[r, "d^1_K"]
    \arrow[d, "\varphi^1"]
& K^2
    \arrow[d, "\varphi^2"]
\\
0 \arrow[r, ""]
& C
    \arrow[r, ""]
&  0.
\end{tikzcd}
\]
Denote by \(M\) the cokernel of \(K^0 \to K^1\). Then, \(\varphi^1\) factors over \(M\), i.e., we get \(\tilde{\varphi^1}:M \to C\). Note that \(M\) is of finite presentation, by construction. Now, since \(A \to B\) is pure, the map \(\Hom_A(M, B) \to \Hom_A(M,C)\) is surjective. Thus, there exists a \(\tilde{\psi^1}:M\to B\) lifting \(\tilde{\varphi^1}:M \to C\). Denote by \(\psi^1\) the composition \(K^1 \to M \to B\). Then, we have a commutative diagram

 \[\begin{tikzcd}[column sep=large, row sep=large]
 K^0
    \arrow[d, "\psi^0"]
    \arrow[r, "d^0_K"]
& K^1
    \arrow[r, "d^1_K"]
    \arrow[d, "\psi^1"]
& K^2
    \arrow[d, "\psi^2"]
\\
0 \arrow[r, ""]
& B
    \arrow[r, ""]
&  0.
\end{tikzcd}
\]
Hence, we get a cochain morphism \(\psi:K \to B[-1]\) lifting \(\varphi\), and we are done.
\end{proof}

\section{BDS models and geometric applications}

Instead of a regular model, one can actually compute \(\mbds\) using a BDS model, which of course includes the case of a resolution of singularities.

\begin{theorem}[Generalization of {\cite[Theorem~3.4]{dedeyn2026measuringbirationalderivedsplinters}}]
\label{thm:bds-model}
    Let \(X\) be a Noetherian scheme which admits a proper birational morphism \(f:X' \to X\) with \(X'\) a BDS. Then, \(\mbds(X) = \lvl^{Rf_*\db(X')}(\sO_X) < \infty\).
\end{theorem}

\begin{proof}
The proof is almost the same as in \cite{dedeyn2026measuringbirationalderivedsplinters}. We just need to remark that the natural map \(\sO_{X'} \to Rh'_*\sO_Z\) splits, since \(X'\) is a BDS. Furthermore, the equality \(\db(X') = \langle Rh'_*\db(Z)\rangle_1\) follows from \cite[Theorem~1.2(2)]{lank2025approximationperfectcomplexesdetects}. The rest of the proof is the same.
\end{proof}

\begin{corollary}\label{cor:resolution-computes-mu}
    Let \(X\) be a Noetherian scheme which admits a resolution of singularities \(f:\tilde{X} \to X\). Then, \(\mbds(X) = \lvl^{Rf_*\db(\tilde{X})}(\sO_X) < \infty\).
\end{corollary}

\begin{proof}
    A quasi-compact regular scheme is a BDS by Lemma~\ref{lemma:perfsplit}.
\end{proof}

Let us now show that \(\mbds\) is finite for quasi-excellent Noetherian schemes. For this, we first need the following lemma.

\begin{lemma}\label{lemma:dominating}
    Let \(\{p_i:Y_i \to X\}_{i=1,\dots,m}\) be maximally dominating morphisms between Noetherian schemes. Then, setting \(p: Y = \coprod Y_i \to X\), \(\mbds(X) \leq e(p)\max \mbds(Y_i)\).
\end{lemma}
\begin{proof}
    Let \(f:Z \to X\) be proper birational, and \(U \subseteq X\) a dense open, such that \(f^{-1}(U) \to U\) is an isomorphism (see \cite[\href{https://stacks.math.columbia.edu/tag/0BAJ}{Tag 0BAJ}]{stacks-project}). Let \(W_i\) be the schematic closure of \(Z \times_X Y_i \times_X U\) in \(Z \times_X Y_i\). Then, the morphisms \(W_i \to Y_i\) are proper, by base change. Moreover, they are birational, since \(Z \times_X Y_i \times_X U \cong p_i^{-1}(U)\) is dense in \(Y_i\) as every component of \(Y_i\) dominates one of \(X\). Setting \(W = \coprod_i W_i\), we get a commutative square

 \[\begin{tikzcd}[column sep=large, row sep=large]
  W \arrow[r, "h"] 
    \arrow[d, "g"]
    & Y \arrow[d, "p"] \\
    Z \arrow[r, "f"]
    & X.
\end{tikzcd}
\]
Then, \(e(f) \leq e(fg) = e(p h) \leq e(p)e(h)\) by Proposition \ref{prop:propertiese}. Now, since \(h\) is the disjoint union of proper birational morphisms \(W_i \to Y_i\), we see that \(e(p)e(h) \leq e(p)\max \mbds(Y_i)\).
\end{proof}
\begin{theorem}\label{theorem:finquasi}

    Let \(X\) be a quasi-excellent Noetherian scheme. Then, \(\mbds(X) < \infty\).
\end{theorem}

\begin{proof}
    The strategy is similar to Aoki’s proof that quasi-excellent schemes admit strong generators \cite{Aoki_2021}.
    First, let us assume that \(X\) is integral. Then, by Gabber's weak local uniformization theorem (see, for example, \cite[Theorem 3.3]{Kurano_2021}), there exists a regular alteration covering \(\{\phi_i:Y_i \to X\}_{i=1,\dots,m}\) of \(X\). Set \(\phi:Y=\coprod_iY_i \to X\). Note that \(Y\) is regular, and each \(\phi_i\) is maximally dominant. Then, by the previous lemma, we get \(\mbds(X) \leq e(\phi)\max \mbds(Y_i)\). Each \(Y_i\) is regular, hence a BDS, thus \(\mbds(X) \leq e(\phi)\). Note that \(\{\phi_i:Y_i \to X\}\) is an h covering. This follows directly from the diagram \cite[(3.1) in Definition 3.2]{Kurano_2021}. To conclude, note that \(e(\phi) < \infty\) by \cite[Proposition 11.25]{bhatt2017projectivitywittvectoraffine}. Now, if \(X\) is not integral, let \(C_i\) be the irreducible components of \(X\) with the reduced subscheme structure. Then, \(\mbds(C_i) < \infty\). Moreover, the map \(p: \coprod C_i \to X\) is proper surjective, and satisfies the conditions of the previous lemma. Hence, \(\mbds(X) \leq e(p)\max\mbds(C_i)\). Now, \(e(p) < \infty\) by \cite[Lemma 3.9]{dey2025devissagegenerationderivedcategories}, and we are done.
\end{proof}

\begin{remark}
    Quasi-excellence is crucial. Indeed, there exist Noetherian rings, with \(\mbds = \infty\) (see Example \ref{ex:noethinfinitembds}).
\end{remark}

\begin{corollary}\label{cor:local-finite}
    Let \(A\) be a local Noetherian ring, then \(\mbds(A) < \infty\).
\end{corollary}

Furthermore, we are also able to weaken the properness assumption of \cite[Proposition 4.5]{dedeyn2026measuringbirationalderivedsplinters}.
\begin{proposition}[{Generalization of \cite[Proposition 4.5]{dedeyn2026measuringbirationalderivedsplinters}}]\label{prop:lowerboundprod}
    Let \(X\) and \(Y\) be two Noetherian schemes over a field \(k\), such that \(X \times_k Y\) is Noetherian as well (e.g., if one scheme is of finite type over \(k\)). Then, \(\max\{\mbds(X), \mbds(Y)\} \leq \mbds(X \times_k Y)\).
\end{proposition}

\begin{proof}
    Note that the projection morphisms are flat, and the derived unit splits. Indeed, consider the cartesian square
    \[
\begin{tikzcd}[column sep=large, row sep=large]
X \times_k Y
    \arrow[r, "p_X"]
    \arrow[d, "p_Y"']
& X
    \arrow[d, "f"] \\
Y
    \arrow[r, "g"]
& \Spec(k).
\end{tikzcd}
\]
Then, by flat base change, we have \(R{p_Y}_*\sO_{X \times_k Y} \cong g^*Rf_*\sO_X\). Note that \(\sO_k \to Rf_*\sO_X\) splits. Applying \(g^*\) to the retraction gives us a splitting of \(\sO_Y \to R{p_Y}_*\sO_{X \times_k Y}\). We conclude by Corollary \ref{cor:flatsplit}.
\end{proof}

We next prove invariance under arbitrary field extensions of a perfect base field. This removes the resolution of singularities hypothesis from \cite{dedeyn2026measuringbirationalderivedsplinters}. Moreover, we establish equality without assuming that the field extension is finite.

\begin{proposition}[Generalization of {\cite[Proposition~4.3]{dedeyn2026measuringbirationalderivedsplinters}}]
\label{prop:mu-field-extension}
Let \(X\) be a reduced scheme of finite type over a perfect field
\(k\). For every field extension \(L/k\), we have
\[
    \mbds(X_L)=\mbds(X).
\]
\end{proposition}

The main idea of the proof is to use blowups and reduce to the smooth case. Indeed, our strategy will be to spread out the ideal sheaf to a smooth extension, and then conclude by base change.

\begin{proof}
For the first inequality, we may assume that \(\mbds(X)<\infty\),
since otherwise the assertion is immediate.
Again, it is enough to test birational blowups. Let \(\cI\subseteq\sO_{X_L}\)
be an ideal sheaf such that
\(
    \pi':\bl_{\cI}(X_L)\longrightarrow X_L
\)
is birational.

By spreading out the ideal sheaf \(\cI\), together with its inclusion
in \(\sO_{X_L}\), we get a finitely generated \(k\)-subalgebra
\(A\subseteq L\) and an ideal sheaf
\(\cI_A\subseteq\sO_{X_A}\) such that, for the natural morphism
\(p:X_L\to X_A\),
\(
    p^*\cI_A\cong\cI
\)
compatibly with the inclusions into \(\sO_{X_L}\).
The ring \(A\) is a domain, since it is a subring of \(L\).
Moreover, \(p\) is flat, so
\(
    p^*\cI_A\longrightarrow\sO_{X_L}
\)
is injective. Thus \(\cI\) is the inverse image ideal of \(\cI_A\).
By
\cite[\href{https://stacks.math.columbia.edu/tag/0805}{Tag~0805}]{stacks-project}, we have a cartesian diagram
\[
\begin{tikzcd}[column sep=large, row sep=large]
\bl_{\cI}(X_L)
    \arrow[r, "\pi'"]
    \arrow[d, "p'"']
& X_L
    \arrow[d, "p"] \\
\bl_{\cI_A}(X_A)
    \arrow[r, "\pi"']
& X_A.
\end{tikzcd}
\]
Set \(Z:=V(\cI)\) and \(Z_A:=V(\cI_A)\). Then
\(
    Z=Z_A\times_{\Spec(A)}\Spec(L).
\)

We claim that \(\pi\) is birational. Suppose otherwise. By
\cite[\href{https://stacks.math.columbia.edu/tag/02OS}{Tag~02OS}]{stacks-project} and
\cite[\href{https://stacks.math.columbia.edu/tag/0BFM}{Tag~0BFM}]{stacks-project}, there would be a generic point
\(\xi\) of \(X_A\) lying in \(Z_A\).
Since \(X_A\to\Spec(A)\) is flat, generalizations lift along this
morphism. The point \(\xi\) therefore maps to the generic point
of \(\Spec(A)\). Writing \(K:=\Frac(A)\), we may
view \(\xi\) as a generic point of \(X_K\) lying in \(Z_K\).

The natural morphism \(s:X_L\to X_K\) is faithfully flat, hence
surjective. Choose a point \(x\in s^{-1}(\{\xi\})\), and then a
generic point \(\eta\) of \(X_L\) such that
\(x\in\overline{\{\eta\}}\).
By continuity,
\(
    s\bigl(\overline{\{\eta\}}\bigr)
    \subseteq\overline{\{s(\eta)\}},
\)
so \(\xi=s(x)\in\overline{\{s(\eta)\}}\), and hence
\(
    \overline{\{\xi\}}
    \subseteq\overline{\{s(\eta)\}}.
\)
Thus, it follows that \(s(\eta)=\xi\). Since \(\xi\in Z_K\), we have \(\eta\in Z\).
Thus \(Z\) contains a generic point of \(X_L\), contradicting the
birationality of \(\pi'\). This proves the claim.

After replacing \(A\) by a localization at a nonzero element and
restricting the descended data accordingly, we may assume that
\(A\) is smooth over \(k\), by
\cite[\href{https://stacks.math.columbia.edu/tag/056V}{Tag~056V}]{stacks-project}.
The morphism \(X_A\to X\) is then smooth, so
Theorem~\ref{thm:mu-smooth} gives
\(
    \mbds(X_A)\leq\mbds(X).
\) Now, Proposition \ref{prop:propertiese} gives \(e(\pi') \leq e(\pi) \leq \mbds(X)\).
Taking the supremum over all birational blowups \(\pi'\) proves \(\mbds(X_L)\leq\mbds(X)\). The reverse inequality follows from
Proposition~\ref{prop:propertiese} \((ii)\), applied to the flat
morphism \(X_L\to X\).
\end{proof}

\begin{theorem}[Generalization of {\cite[Theorem~4.4]{dedeyn2026measuringbirationalderivedsplinters}}]
\label{thm:bds-field-extension}
Let \(X\) be a scheme of finite type over a perfect field \(k\).
The following are equivalent:
\begin{enumerate}[(i)]
    \item \(X\) is a BDS;
    \item \(X_L\) is a BDS for every field extension \(L/k\);
    \item \(X_L\) is a BDS for some field extension \(L/k\).
\end{enumerate}
\end{theorem}

\begin{proof}
This follows from Proposition~\ref{prop:mu-field-extension} and
\cite[Proposition~4.1]{dedeyn2026measuringbirationalderivedsplinters}.
\end{proof}

Finally, we can generalize \cite[Theorem~4.6]{dedeyn2026measuringbirationalderivedsplinters}.

For this, let us make a short definition.

\begin{definition}
    Let \(X\) be a scheme of finite type over \(k\). We define \[\lambda(X) =  \min \{e(p) \ | \ p:Z \to X \textnormal{ proper surjective and maximally dominating and } Z \textnormal{ regular} \}. \]
\end{definition}

Recall the definition of a maximally dominating morphism.

\begin{definition}\label{def:max-dom}
A morphism \(f: Y\to X\) of Noetherian schemes is \textit{maximally dominating} if it maps every generic point of an irreducible component of \(Y\) to a generic point of an irreducible component of \(X\); equivalently, every irreducible component of \(Y\) dominates an irreducible component of \(X\).
\end{definition}

Note that by Gabber (see \cite[Theorem 3.5]{AST_2014__363-364__167_0}), such a \(p\) exists. Since \(p\) is an h cover, we have \(e(p) < \infty\).

\begin{theorem}[Generalization of {\cite[Theorem~4.6]{dedeyn2026measuringbirationalderivedsplinters}}]
\label{thm:mu-product}
    Let \(X\) and \(Y\) be Noetherian schemes over a perfect field \(k\). Furthermore, suppose that \(X\) is of finite type and \(Y\) is reduced. 
    \[
        \mbds(X \times Y)
        \leq
       \lambda(X)\mbds(Y).
    \]
\end{theorem}

The original theorem requires a resolution of singularities to exist on both factors. Using our smooth ascent statement, combined with Lemma \ref{lemma:dominating}, we can give a resolution independent bound.
\begin{proof}
For any such \(p:Z \to X\), we have \(\mbds(X \times_k Y) \leq e(p \times_k \id_Y)\mbds(Z \times_k Y) \leq e(p)\mbds(Y)\). The first inequality is Lemma \ref{lemma:dominating}, while the second one is smooth ascent and Proposition \ref{prop:propertiese}. Taking the minimum gives the desired statement. \qedhere
\end{proof}

\begin{remark}
    \begin{enumerate}[(i)]
        \item We always have \(\mbds(X) \leq \min e(p)\) by Lemma \ref{lemma:dominating}.
        \item If \(X\) admits a resolution of singularities \(f:\tilde{X} \to X\), then \(f\) is proper, surjective and maximally dominating with regular source, hence \(\mbds(X) = \min e(p)\), and we recover \cite[Theorem~4.6]{dedeyn2026measuringbirationalderivedsplinters} under the additional assumption that \(X\) admits a resolution of singularities.
    \end{enumerate}
\end{remark}

\begin{corollary}\label{cor:prodderivedsplinter}
    Let \(X\) be a derived splinter of finite type over a perfect field \(k\), and \(Y\) be a reduced Noetherian scheme over \(k\). Then, \(\mbds(X \times_k Y) = \mbds(Y)\). In particular, the product of a derived splinter with a birational derived splinter is a birational derived splinter.
\end{corollary}

\section{Upper semicontinuity}

For a fixed proper birational morphism \(f:Y \to X\), the vanishing of \(\delta_f^{\tln}\) is an open condition. Whether this is an open condition for \(\mbds\) however, is a difficult question. We mention several special cases in which \(\mbds\) is upper semicontinuous.

\begin{proposition}\label{prop:resuppercont}
    Let \(f:Y \to X\) be a proper birational morphism of Noetherian schemes. Assume that \(Y\) is a BDS. Then for \(n \in \mathbb{N}\), \(\{x \in X | \mbds(\sO_{X,x}) \leq n\}\) is open.
\end{proposition}

\begin{proof}
    Using smooth ascent, we may reduce to the case that \(X = \Spec(A)\). Note that \(f_p:Y \times_A \Spec(A_p) \to \Spec(A_p)\) is proper birational, and \(Y \times_A \Spec(A_p)\) is a BDS by Proposition \ref{prop:locageneral}. Suppose \(\mbds(A_p) \leq n\), then \(\delta_{f_p}^{\otimes^{\mathbf L}n}: I_{f_p}^{\otimes^{\mathbf L}n} \to A_p\) is zero in \(\dc(A_p)\). Now, note that \(\delta_{f_p}^{\otimes^{\mathbf L}n} = \delta_{f}^{\otimes^{\mathbf L}n} \otimes_A A_p\). Moreover, we have \(\Hom_{\dc(A_p)}(I_{f_p}^{\otimes^{\mathbf L}n}, A_p) = \Hom_{\dc(A)}(I_{f}^{\otimes^{\mathbf L}n},A)_p\). Thus, there exists a \(t \notin p\) such that \(\delta_{f}^{\otimes^{\mathbf L}n} \otimes_A A_t = 0\). Then, for all \(q \in \dc(t)\), one has \(\mbds(A_q) \leq n\).
\end{proof}

\begin{remark}
    In particular, this holds whenever \(X\) admits a resolution of singularities. For example, for varieties over fields of characteristic zero.
\end{remark}

We will now consider the case of schemes over fields of characteristic \(p>0\). As we will see, the ideals \(\Ann(\delta_f^{\tln})\) admit the same Frobenius compatibility as the trace ideals do. This allows us to use the finiteness argument used by Lyu.

\begin{definition}[{\cite[Definition 3.1.1]{datta2022opennesssplinterlociprime}}]
    An ideal \(I\) of \(A\) is called \textit{uniformly F-compatible} if for all \(m \in \mathbb{N}_{>0}\) and all \(A\)-linear maps \(\varphi:F_*^mA \to A\), we have \(\varphi(F_*^m(I)) \subseteq I\).
\end{definition}

\begin{lemma}\label{lemma:F-compatible}
    Let \(A\) be an \(\mathbb{F}_p\)-algebra and let \(f:Y \to \Spec(A)\) be a qcqs morphism. Then, for every \(n \geq 1\), the ideal \(\Ann(\delta_f^{\tln})\) is uniformly F-compatible.
\end{lemma}

\begin{proof}
    Note that we have a commutative diagram

     \[\begin{tikzcd}[column sep=large, row sep=large]
 Y
    \arrow[d, "f"]
    \arrow[r, "F^m"]
& Y
    \arrow[d, "f"]
\\
\Spec(A) \arrow[r, "F^m"]
& \Spec(A).
\end{tikzcd}
\]

Note that we have an induced morphism \(Rf_*\sO_Y \to Rf_*F_*^m\sO_Y = F_*^mRf_*\sO_Y\). Moreover, we have a commutative diagram

\[\begin{tikzcd}
  I_f
    \arrow[r, "\delta_f"]
    \arrow[d, dotted]
& A
    \arrow[r, ""]
    \arrow[d, ""]
& Rf_*\sO_Y
    \arrow[d, ""]
\\
F_*^mI_f \arrow[r, "F_*^m\delta_f"]
& F_*^mA
    \arrow[r, ""]
&  F_*^mR{f}_*\sO_{Y},
\end{tikzcd}
\]

where the left dotted arrow exists by taking fibers. Note that \(F^m_*\) has a lax monoidal structure (see, for example, \cite[\href{https://stacks.math.columbia.edu/tag/0B68}{Tag 0B68}]{stacks-project}), hence we have a commutative diagram

 \[\begin{tikzcd}[column sep=large, row sep=large]
  I_f^{\tln}
    \arrow[r, "\delta_f^{\tln}"]
    \arrow[d, ""]
& A
    \arrow[d, ""]
\\
(F_*^mI_f)^{\tln} 
    \arrow[r, "(F_*^m\delta_f)^{\tln}"] 
    \arrow[d, ""]
& F_*^mA 
\\
F_*^m(I_f^{\tln}) \arrow[ur, "F_*(\delta_f^{\tln})"].
\end{tikzcd}
\]

Thus, for \(r \in \Ann(\delta_f^{\tln})\), denote by \(m_r\) its associated multiplication morphism. Then, we have

 \[\begin{tikzcd}[column sep=large, row sep=large]
  I_f^{\tln}
    \arrow[r, "\delta_f^{\tln}"]
    \arrow[d, ""]
& A
    \arrow[rr, "m_{\varphi(F_*^mr)}"]
    \arrow[d, ""]
&& A
\\
F_*^m(I_f^{\tln}) \arrow[r, "F_*^m(\delta_f^{\tln})"]
& F_*^mA
    \arrow[r, "F_*^m(m_r)"]
&  F_*^mA \arrow[ur, "\varphi"].
\end{tikzcd}
\]

By definition, the composition of the bottom arrows is zero, hence so is the composition of the top arrows. Hence, \(\varphi(F_*^mr) \in \Ann(\delta_f^{\tln})\).
\end{proof}

\begin{proposition}\label{prop:finiteann}
    Let \(A\) be a Noetherian F-pure \(\mathbb{F}_p\)-algebra. Assume that one of the following conditions holds:
    \begin{enumerate}[(i)]
        \item \(R\) is a Noetherian semilocal \(\mathbb{F}_p\)-algebra, \(A\) essentially of finite type over \(R\), \(R\) F-pure and \(R \to A\) F-pure;
        \item \(A\) is F-finite;
        \item \(A\) is essentially of finite type over a
        Noetherian semilocal G-ring.
    \end{enumerate}
    Then, the set of ideals \(\Sigma_A=\{\Ann(\delta_f^{\tln}) |f:Y \to \Spec(A) \text{ is proper, } n\in\mathbb{N}_{>0}\}\) is finite.
\end{proposition}

\begin{proof}
    The proof is just as in \cite[Theorem 7.4]{lyu2022propertiesbirationalderivedsplinters}. Note that Lyu only considers the local case. However, for a semilocal ring \(R\), one can reduce to the local case by looking at the faithfully flat morphism \(R \to \prod_{m \in \text{MSpec}(R)}R_m\).
\end{proof}

\begin{theorem}[see also {\cite[Theorem 7.8]{lyu2022propertiesbirationalderivedsplinters}}]\label{thm:pureuppercont}
    Let \(A\) be as in Proposition \ref{prop:finiteann}. Then, for any \(n \in \mathbb{N}_{>0}\), the set \(\{\fp \in \Spec(A) | \mbds(A_\fp) \leq n \}\) is open.
\end{theorem}
\begin{proof}
Set \(\Sigma^n_A=\{\Ann(\delta_f^{\tln}) |f:Y \to \Spec(A) \text{ is proper birational}\}\). We clearly have \(\{\fp \in \Spec(A) | \mbds(A_\fp) \leq n \} \subseteq \bigcap_{\mathfrak{a} \in \Sigma^n_A} {\Spec(A)\setminus V(\mathfrak{a})}\). Now, suppose that \(\mathfrak{p} \notin \{\fp \in \Spec(A) | \mbds(A_p) \leq n \}\), but \(\mathfrak{p} \in \bigcap_{\mathfrak{a} \in \Sigma^n_A} {\Spec(A)\setminus V(\mathfrak{a})}\). Then, there exists a birational blowup \(\pi:\bl_{J}(A_{\mathfrak{p}}) \to \Spec(A_{\mathfrak{p}})\) such that \(\Ann(\delta_{\pi}^{\tln})\) is a proper ideal of \(A_{\mathfrak{p}}\). Using the same methods as in Lemma \ref{lemma:loca}, we can extend \(\pi\) to a birational blowup \(\pi':\bl_I(A) \to \Spec(A)\). By flat base change, this means that \(\mathfrak{p} \in V(\Ann(\delta_{\pi'}^{\tln}))\), which is a contradiction.
\end{proof}

\section{Birational pre-closure and Briançon-Skoda bounds}

In \cite{ma2026briancconskodatheorempseudorationaldu}, Ma, McDonald, R.G., and Schwede show a Briançon-Skoda-type containment for birational derived splinters. Explicitly, they show that  \(\overline{J^{r+k-1}} \subseteq J^k\) for every ideal \(J \subseteq A\), where \(A\) is a birational derived splinter, and \(J\) is generated by \(r\) elements (see \cite[Theorem 3.12]{ma2026briancconskodatheorempseudorationaldu}). Moreover, they introduce the notion of the \textit{birational pre-closure} of an ideal \(J\) of a reduced Noetherian ring \(A\), which is defined as \[J^{\operatorname{Bir}} = \bigcup_{f:Y \to \Spec(A) \text{ proper birational}} \ker(A \to H^0(A/J \tensorl Rf_*\sO_Y)).\]
Clearly, one always has the containment \(J \subseteq J^{\bir}\). If \(A\) is a birational derived splinter, the converse holds as well. The next proposition shows the connection to \(\mbds(A)\).

\begin{proposition}\label{prop:biratideal}
    Let \(A\) be a reduced Noetherian ring. Suppose that \(\mbds(A) \leq N < \infty\). Then, \((J^{\bir})^N \subseteq J\) for every ideal \(J \subseteq A\).
\end{proposition}

\begin{proof}
     Fix a proper birational morphism \(f:Y \to \Spec(A)\) and \(r_1,\dots,r_N \in \ker(A \to H^0(A/J \tensorl Rf_*\sO_Y))\). First, let us tensor the unit triangle to get a distinguished triangle \(I_f \tensorl A/J \to A/J \to Rf_*\sO_Y \tensorl A/J \to I_f \tensorl A/J[1] \).
    Note that 
    \(A/J \xrightarrow{\cdot r_i} A/J \xrightarrow{u_A \tensorl \id} Rf_*\sO_Y \tensorl A/J\) is zero. Indeed, \(\Hom_{\dc(A)}(A, Rf_*\sO_Y \tensorl A/J) = H^0(Rf_*\sO_Y \tensorl A/J)\), thus multiplication by \(r_i\) on \(Rf_*\sO_Y \tensorl A/J\) is zero.
    Hence,  \(A/J \xrightarrow{\cdot r_i} A/J \) factors over \(I_f \tensorl A/J \to A/J\). By naturality of scalar multiplication, it follows that \(A/J \xrightarrow{\cdot r_1\cdot_{\dots}\cdot r_N} A/J \) factors over \(I_f^{\tensorl{N}} \tensorl A/J \xrightarrow{\delta_f^{\tensorl N} \tensorl \id} A/J\), which is zero. Thus \(A/J \xrightarrow{\cdot r_1\cdot_{\dots}\cdot r_N} A/J \) is zero in \(\dc(A)\), hence as a morphism of \(A\)-modules. Thus, \(r_1\cdot_{\dots}\cdot r_N \in J\). To conclude, note that for any \(r_1,\dots r_N \in J^{\operatorname{Bir}}\), we can find a proper birational morphism \(f:Y \to \Spec(A)\) such that all \(r_i \in \ker(A \to H^0(A/J \tensorl Rf_*\sO_Y))\) (take a common refinement, and conclude by induction).
\end{proof}
Combining this with \cite[Proposition 4.8]{ma2026briancconskodatheorempseudorationaldu}, we get a weaker Briançon-Skoda-type containment.
\begin{corollary}\label{cor:skoda}
    Let \(A\) be a reduced Noetherian ring with \(\mbds(A) \leq N < \infty\). Let \(J\) be an ideal generated by \(r \geq 1\) elements. Then, for every \(k \geq 1\), one has
    \((\overline{J^{r+k-1}})^N \subseteq J^k\).
\end{corollary}
\begin{proof}
    This follows from the previous proposition combined with \cite[Proposition 4.8]{ma2026briancconskodatheorempseudorationaldu}.
\end{proof}

\begin{remark}
    If \(A\) is \(d\)-dimensional, one has \( (\overline{J^{d+k-1}})^N \subseteq J^k\) as well (since the analytic spread is bounded by the Krull dimension). 
\end{remark}

Hence, by Theorem \ref{theorem:finquasi}, for every reduced quasi-excellent Noetherian ring \(A\), there exists such a finite integer \(N\). In the case that \(A\) is finite dimensional, the existence of such a bound is already implied by \cite[Corollary 5.4]{ma2026briancconskodatheorempseudorationaldu}. Indeed, the statement is that there exists a \(c > 0\) such that \(\overline{J^n} \subseteq J^{n-c}\) for every \(n \geq c\). Taking \(n=c+1\), we get \({\overline{J^{r+k-1}}}^{c+1} \subseteq \overline{J^{{(r+k-1)}(c+1)}} \subseteq  \overline{J^{k(c+1)}} \subseteq J^{k}\). Our result identifies \(\mbds(A)\) as an admissible outer exponent.

\begin{definition}
    Let \(A\) be a reduced Noetherian ring. Define \(\gamma_{\bir}(A) = \min \{n \in \mathbb{N}_{>0} | (J^{\bir})^n \subseteq J \text{ for every ideal } J \subseteq A\}\).
\end{definition}

We know that \(\gamma_{\bir}(A) \leq \mbds(A)\). A natural question is whether the reverse inclusion also holds, but this is not true in general, see Example \ref{ex:gammanotmu}. However, the following theorem gives an equivalent definition of BDS using \(\gamma_{\bir}\).

\begin{theorem}\label{thm:bdspreclosureeq}
    Let \(A\) be a reduced Noetherian ring. Then, \(\mbds(A) = 1\), i.e., \(A\) is a BDS, if and only if \(\gamma_{\bir}(A) = 1\).
\end{theorem}

For the proof, we need the following technical lemma, which is the analogue of \cite[Theorem on page 155]{Hochster2007TightClosure}.

\begin{lemma}
    Let \((A, \fm, k)\) be a complete local Noetherian ring, and denote by \(E\) the injective hull of \(k\) over \(A\). Let \(C \in \dc(A)\), and \(A \to C\) a morphism in \(\dc(A)\). Then, \(A \to C\) splits if and only if \(E \to H^0(C \tensorl E)\) is injective.
\end{lemma}
\begin{proof}
    One implication is clear. Now, suppose that \(E \to H^0(C \tensorl E)\) is injective, then it splits, since \(E\) is injective. Now, note that by tensor-hom, we have \(\Hom_{\dc(A)}(C \tensorl E, E) = \Hom_{\dc(A)}(C, \Hom_{A}(E,E)) = \Hom_{\dc(A)}(C, A)\), where the last equality comes from \cite[\href{https://stacks.math.columbia.edu/tag/08Z6}{Tag 08Z6}]{stacks-project}. Now, since \(E\) is injective, we have \(\Hom_{\dc(A)}(H^0(C \tensorl E),E) = \Hom_{\dc(A)}(C\tensorl E, E)\). Thus, a splitting of \(E \to H^0(C \tensorl E)\) gives us one of \(A \to C\).
\end{proof}
\begin{proof}[Proof of Theorem~\ref{thm:bdspreclosureeq}]
    Since \(\gamma_{\bir}(A) \leq \mbds(A)\), one direction is done. 
    First, let us show that if \(\gamma_{\bir}(A) = 1\), then \(A\) is normal. For this, let \(S\) be the set of all nonzerodivisors of \(A\), and \(\frac{a}{b} \in S^{-1}A\) an integral element. Then, the morphism \(A \to A[\frac{a}{b}]\) is finite birational. Set \(J = (b)\), and note that \(a\) is in the kernel of \(A \to A/J \otimes A[\frac{a}{b}]\), thus \(a \in J^{\bir} = J\), and \(A\) is normal. Now, one notes that \(\gamma_{\bir}(A_\fp) = 1\) as well, thus we are reduced to the case that \(A\) is local. 
    Let \(f:Y \to \Spec(A)\) be proper birational. Then, \(A/J \to H^0(Rf_*\sO_Y\tensorl A/J)\) is injective. Note that, since \(A\) is approximately Gorenstein, by \cite[Proposition on page 157]{Hochster2007TightClosure}., the injective hull of the residue field of \(A\) is a direct limit of \(A/J\) for some ideals, thus, since filtered colimits are exact, we have that \(E \to H^0(Rf_*\sO_Y\tensorl E)\) is injective. Thus, \(E \otimes \hat{A} \to H^0((E \otimes \hat{A})  \tensorl_{\hat{A}} Rf'_*\sO_{Y_{\hat{A}}})\) is injective, where \(f':Y_{\hat{A}} \to \Spec(\hat{A})\) is the base change. Now, note that \(E \otimes \hat{A} = E_{\hat{A}}\) where \(E_{\hat{A}}\) is the injective hull of the residue field in \(\hat{A}\). By \cite[\href{https://stacks.math.columbia.edu/tag/08Z5}{Tag 08Z5}]{stacks-project}, we have \(E_{\hat{A}} = E\) as \(A\)-modules, hence \(E\) has a natural \(\hat{A}\)-module structure. Furthermore, the morphism \(E \to E \otimes_A \hat{A} \) is injective. To see that this is an \(\hat{A}\)-module morphism, let \(e \in E\) and \(\hat{a} \in \hat{A}\). By \cite[\href{https://stacks.math.columbia.edu/tag/08Z4}{Tag 08Z4}]{stacks-project}, there exists an \(n\) such that \(\fm^ne = 0\). Then, since \(A/\fm^n \cong \hat{A}/\fm^n\hat{A}\), we can choose an \(a \in A\) such that \(a - \hat{a} \in \fm^n\hat{A}\), thus \(ae = \hat{a}e\), and \(\hat{A}\)-linearity follows. Surjectivity follows in the same way.
    Thus, by the previous lemma, it follows that \(\hat{A} \to Rf'_*\sO_{Y_{\hat{A}}}\) splits. Since \(A \to \hat{A}\) is faithfully flat, it follows that \(A \to Rf_*\sO_Y\) splits (see the proof of Theorem~\ref{thm:faithfullyflat}).
\end{proof}

One can compare this to the fact that a Noetherian domain \(A\) is a splinter if and only if every ideal \(J\) is plus-closed, i.e., \(J = J^+\) (see \cite[Lemma 2.3.1]{datta2021permanencepropertiesderivedsplinters}). The previous proof relies on the properties of approximately Gorenstein rings, just as the analogue statement by Datta--Tucker (see also \cite[Lemma 2.2.6]{datta2021permanencepropertiesderivedsplinters}). 
Moreover, we can mirror some of Datta--Tucker's description of the splinter locus in \cite[§4]{datta2022opennesssplinterlociprime} for birational derived splinters.

\begin{definition}[see {\cite[Definition 3.2.6]{datta2022opennesssplinterlociprime}}]
    Let \(A\) be a reduced Noetherian ring and \(f:Y \to \Spec(A)\) a proper birational morphism. For \(J \subseteq A\) an ideal, define \(J^f = \ker(A \to H^0(Rf_*\sO_Y \tensorl A/J))\). Moreover, one defines \(T_f = \bigcap_{J} (J:J^f)\).
\end{definition}

The following is the analogue of \cite[Lemma 3.2.7]{datta2022opennesssplinterlociprime} for proper birational morphisms.
\begin{lemma}
Let \(A\) be a reduced Noetherian ring and \(f:Y \to \Spec(A)\) a proper birational morphism. Then, \(\mathfrak{t}(f) \subseteq T_f\).
\end{lemma}
\begin{proof}
    Let \(x \in \mathfrak{t}(f)\), i.e., there exists \(\varphi \in \Hom_{D(A)}(Rf_*\sO_Y, A)\) such that \(\varphi(u_f(1)) = x\). Let now \(r \in J^f\), we need to show that \(xr \in J\). For this, note that \(A \to Rf_*\sO_Y \to A\) is multiplication by \(x\). Tensoring with \(A/J\) and taking \(H^0\) yields \(\psi:A/J \to H^0(Rf_*\sO_Y \tensorl A/J) \to A/J\), which is still multiplication with \(x\), thus \(\psi(r) = xr\). However, \(r \in \ker(A/J \to H^0(Rf_*\sO_Y \tensorl A/J))\), hence \(\psi(r) = 0\) and \(rx \in J\).
\end{proof}

\begin{proposition}
    If \(A\) is a approximately Gorenstein reduced Noetherian ring, then \(\mathfrak{t}(f) = T_f\).
\end{proposition}
\begin{proof}
    The proof is based on \cite[Corollary 3.3.3]{datta2022opennesssplinterlociprime} (and \cite[Theorem 3.12]{pérez2021characteristicfreetestideals}).
    Let us first assume that \(A\) is local with residue field \(k\). Denote by \(E\) the injective hull of \(k\) in \(A\). Define \(N= \bigcap_{J \subseteq A} \ker(E \to H^0(Rf_*\sO_Y \tensorl A/J \tensorl E))\). Since \(E\) is Artinian, we can write \(N = \bigcap_{i=1}^n \ker(E \to H^0(Rf_*\sO_Y \tensorl A/J_i \tensorl E))\). For ease of notation, write \(M_i =H^0(Rf_*\sO_Y \tensorl A/J_i \tensorl E)\). We can now define \(\phi:E \to \bigoplus M_i\) and see that \(\ker \phi = N\). 
    Now, suppose that \(c \in T_f\), then \(c\ker \phi = 0\). Indeed, we can write \(E\) as the limit of \(A/I_i\), and since \(cI_i^f \subseteq I_i\), it follows that \(c\ker \phi = 0\). In particular, \(\ker \phi \subseteq \Ann_E(c)\), and hence by Matlis duality, \(\hat{A}/c\hat{A} = \Hom_{\hat{A}}(\Ann_E(c), E) \twoheadrightarrow \Hom_{\hat{A}}(\ker \phi, E)\). Now, apply \(\Hom_A(-,E)\) to the exact sequence \(0 \to \ker \phi \to E \to \bigoplus M_i\). This yields
    \[
    \bigoplus\Hom_A(M_i, E) \to \hat{A} \to \Hom_{\hat{A}}(\ker \phi, E) \to 0.
    \]
    Observe that 
    \begin{align*}
        \Hom_A(M_i, E) &= \Hom_A(H^0(Rf_*\sO_Y \tensorl A/J_i \tensorl E), E) = \Hom_{D(A)}(Rf_*\sO_Y \tensorl A/J_i \tensorl E, E) \\
        &= \Hom_{D(A)}(Rf_*\sO_Y \tensorl A/J_i, \hat{A}) = \Hom_{D(\hat{A})}(Rf_*\sO_Y \tensorl A/J_i \tensorl \hat{A}, \hat{A}).
    \end{align*}
     
    It follows that
    \[
    \Hom_{D(\hat{A})}(\ker \phi, E) = \hat{A}/\sum\im(\Hom_{D(\hat{A})}(Rf_*\sO_Y \tensorl A/J_i \tensorl \hat{A}, \hat{A}) \to \hat{A}).
    \]
    Since we have a surjection \(\hat{A}/c\hat{A} = \Hom_{\hat{A}}(\Ann_E(c), E) \twoheadrightarrow \Hom_{\hat{A}}(\ker \phi, E)\), it thus follows that \(c\hat{A} \subseteq \sum\im(\Hom_{D(\hat{A})}(Rf_*\sO_Y \tensorl A/J_i \tensorl \hat{A}, \hat{A}) \to \hat{A})\). In particular, if \(A\) is complete, it follows that \(T_f \subseteq \mathfrak{t}(f)\). 
    If \(A\) is not complete, it follows by faithfully flat base change (using \cite[\href{https://stacks.math.columbia.edu/tag/0A6A}{Tag 0A6A}]{stacks-project}). 
    Thus, if \(A\) is local, we have \(T_f \subseteq \mathfrak{t}(f)\). Since we already have \(\mathfrak{t}(f) \subseteq T_f\), it is enough to show that \((T_f)_{\fp} = T_{f_{\fp}}\). Indeed, we have \[
    (T_f)_{\fp} \subseteq \bigcap_{J}(J:J^f)_{\fp} = \bigcap_{J}(J_{\fp}:(J^f)_{\fp}) = T_{f_{\fp}}.
    \]
    Here, the last equality follows from the fact that \((J^f)_{\fp} = J^{f_{\fp}}\).
\end{proof}

\begin{corollary}
    Let \(\mathcal{C}_{\bir} = \{f:\bl_I(\Spec(A)) \to \Spec(A) \ | \ f \text{ is birational} \}\). Then, for a reduced Noetherian ring \(A\), the following are equivalent
    \begin{enumerate}[(i)]
        \item \(A\) is a BDS;
        \item \(\bigcap_{f \in \mathcal{C}_{\bir}} \mathfrak{t}(f) = A\) and
        \item \(\bigcap_{f \in \mathcal{C}_{\bir}} T_f = A\)
    \end{enumerate}
\end{corollary}

\section{Examples}

We first give an example showing that \(\mbds\) is not local, and does not descend under faithfully flat morphisms of global schemes.

\begin{example}[\(\mbds\) is not local]\label{ex:non-local}
    Let \(\pi:E \to D\) be a connected finite étale double cover of smooth projective connected curves over an algebraically closed field \(k\) of characteristic 2. Put \(V = \pi_*\sO_E\), \(X = \Spec_D(\sO_D + tV[t])\) and denote by \(i:D \hookrightarrow X\) the closed immersion cut out by positive degree terms. Then, \(X\) is an integral quasi-projective surface with \(\mbds(X) = 3\), but
    \(\mbds(\sO_{X,x}) = \begin{cases}
    2, x \in D \\
    1, x \notin D.
    \end{cases}\)
    Moreover, \(\mbds(X \times_D E) = 2\).

    Indeed, let \(\xi \in \Ext^1(\sO_D, \sO_D) = \Hom_{\db(D)}(\sO_D[-1], \sO_D)\) denote the class of the trace sequence, i.e.,
    \[
    0 \to \sO_D \to V \xrightarrow[]{\text{Tr}} \sO_D \to 0.
    \]
    Note that this sequence does not split, since \(H^0(D, V) = H^0(D, \sO_D) = k\). However, \(\xi^2 = 0\), since \(H^2(D, \sO_D) = 0\).
    The inclusion \(\sO_D + tV[t] \hookrightarrow V[t]\) then induces the finite normalization morphism \(\nu:E \times \bA^1 \to X\). Let us denote the conductor of \(\sO_X \to \nu_*\sO_{E \times \bA^1}\) by \(\fc\). One can see that \(\fc = t(\nu_*\sO_{E \times \bA^1})\), as well as \(\sO_X/\fc = i_*\sO_D\), and \(\nu_*\sO_{E \times \bA^1}/\sO_X \cong i_*\sO_D\).
    It follows that we have a short exact sequence \[
    0 \to \sO_X \to \nu_*\sO_{E \times \bA^1} \to i_*\sO_D \to 0,
    \]
    which is induced by the normalization. Since \(E \times \bA^1\) is regular, it follows that \(\mbds(X) = e(\nu)\) (by Theorem \ref{thm:bds-model}). 
    Observe that étale locally on \(D\), \(X\) is cut out by \(uv= 0\) over a smooth curve, and \(\nu_*\sO_{E \times \bA^1} = \sO_X/(u) \oplus \sO_X/(v)\). It follows that \(\sO_X\) is Gorenstein, and \(\nu_*\sO_{E \times \bA^1}\) is maximal Cohen-Macaulay. Thus, for \(\DD(-) = R\mathcal{H}om_X(-, \sO_X)\), it follows by Gorenstein duality (see \cite[\href{https://stacks.math.columbia.edu/tag/0B5A}{Tag 0B5A}]{stacks-project}), that \(\DD(\nu_*\sO_{E \times \bA^1}) = \mathcal{H}om(\nu_*\sO_{E \times \bA^1}, \sO_X) = \fc\). Dualizing \(i_*\sO_D[-1] \xrightarrow[]{\delta} \sO_X \to \nu_*\sO_{E \times \bA^1}\) gives \(\DD(\delta) = q:\sO_X \twoheadrightarrow i_*\sO_D\). By tensor-hom adjunction, one sees that \(\delta^{\tensorl n+1}\) corresponds to \(q\circ\delta^{\tensorl n}\). 
    For \(n=1\), note that the pushout of the normalization sequence by \(q\) is the same as the pushforward of the trace sequence by \(i\), i.e., \(q \circ \delta = i_*\xi\). Since \(i_*\xi \neq 0\), it follows that \(\mbds(X) > 2\). Indeed, if \(i_*\xi = 0\), then for \(p:X \to D\), one has \(p_*i_*\xi = \xi = 0\), which is a contradiction. However, since \(\xi^2 = 0\), it follows that \(q \circ \delta^{\tensorl 2} = 0\), hence \(\mbds(X) = 3\).
    For the local values, note that the trace sequence splits locally, implying \(\mbds(\sO_{X,x}) \leq 2\). Since \(\mathcal{H}om(\nu_*\sO_{E \times \bA^1}, \sO_X) = \fc\), it follows that for \(x \notin D\), \(\mbds(\sO_{X,x}) = 1\) and \(\mbds(\sO_{X,x}) = 2\) for \(x \in D\).
    To conclude, note that after pulling back to \(E\), the double cover splits globally, and hence the same argument gives \(\mbds(X \times_D E) = 2\) (since the trace sequence splits).
\end{example}

\begin{theorem}[\(\mbds\) of plane curve singularities]\label{thm:plane-curve-multiplicity}
    Let \(k\) be a field and let \(0 \neq f \in (x,y)k[[x,y]]\).
    Suppose that \(A = k[[x,y]]/(f)\) is reduced, and write
    \(\fm = (x,y)A\). Then
    \[
      \mbds(A)
        = \operatorname{ord}_{(x,y)}(f)
        = e_{\fm}(A).
    \]
    Here, \(e_\fm(A)\) denotes the Hilbert--Samuel multiplicity of \(A\).
\end{theorem}

\begin{proof}
    Set \(n = \operatorname{ord}_{(x,y)}(f)\).
    If \(n=1\), then \(A\) is regular and the assertion follows.
    Hence assume that \(n \geq 2\). After a finite separable extension of \(k\), if necessary (i.e., if \(k\) is finite),
    and a linear change of coordinates, we may assume that
    \(
        \operatorname{ord}_y f(0,y) = n.
    \)
    For a finite separable extension \(k'/k\), the map
    \(
        A \longrightarrow A\otimes_k k'
        \cong k'[[x,y]]/(f)
    \)
    is faithfully flat and finite \'etale. Thus smooth ascent
    and faithfully flat descent show that this change
    preserves \(\mbds\). Write \(R = k[[x]]\). By Weierstrass preparation,
    we can write \(f = uF\), where \(u\) is a unit in \(k[[x,y]]\) and \(F = y^n+a_1y^{n-1}+\cdots+a_n \in R[y]\) with \(a_i \in x^iR \). Hence, \(A \cong R[y]/(F)\).
    In particular, \(A\) is finite free over \(R\), and \(x\)
    is a nonzerodivisor on \(A\).

    Let \(B\) be the normalization of \(A\).
    Since \(A\) is excellent, \(B\) is finite over \(A\).
    Moreover, \(B\) is regular, since it is a normal Noetherian ring of dimension \(1\). Thus the normalization
    \(
        \nu:\Spec(B)\to \Spec(A)
    \)
    is a BDS model. Thus, we have,
    \(
        \mbds(A)
        =
        \lvl^{
            \nu_*\db(B)
        }(A).
    \)

    Let us first show that \(\mbds(A) \leq n\). Let \(K=\operatorname{Frac}(R)\), and choose a finite extension
    \(L/K\) over which \(F\) splits, and let \(S\) be the
    integral closure of \(R\) in \(L\).
    Since \(R\) is a complete DVR, \(S\) is a finite DVR over \(R\).
    Write
    \(F(T)=\prod_{i=1}^{n}(T-\alpha_i)\) in \(S[T]\).
    Now, note that the inclusion \(R\hookrightarrow S\) splits as a map of
    \(R\)-modules. Indeed, \(S/R\) is torsion-free. Suppose not, then there exist 
    \(0\neq r\in R\) and \(s \in S\) such that \(rs\in R\). Thus, \(s \in K\), but since \(R\) is normal, this means that \(s \in R\). Hence, \(S/R\) is a finite free \(R\)-module.
    Tensoring the inclusion shows that \(A\) is an \(A\)-module direct summand of \(A \otimes_R S = S[T]/(F)\). For \(0\leq j\leq n\), set \(P_j(T)=\prod_{i=1}^{j}(T-\alpha_i)\), \(P_0(T)=1.\)
    The ideals generated by these polynomials give a filtration
    \[
        S[T]/(F)=(P_0)/(F)\supseteq(P_1)/(F)\supseteq
        \cdots\supseteq(P_n)/(F)=0.
    \]
    For \(1\leq j\leq n\), each successive quotient can be identified with \(S[T]/(T-\alpha_j) \cong S\).
    Their \(A\)-module structure is induced by the evaluation
    map \(A\to S\), \(y\mapsto\alpha_j\). These evaluation maps factor through \(B\). Indeed, its kernel is a minimal prime of \(A\), which we denote by \(\fp\). Then, the induced embedding of the fraction field of \(A/\fp\) into \(L\), sends the normalization of \(A/\fp\) into \(S\). This follows from the fact that an element integral over \(A/\fp\) is integral over \(R\). Then, since the normalization \(B\) is the product of the normalizations of \(A\) modulo the minimal prime ideals, the claim follows. Each successive quotient is therefore a finite \(B\)-module. Now, note that \(A\) is a direct summand of \(S[T]/(F)\), which is obtained by \(n\) successive extensions of finite \(B\)-modules, hence \(\mbds(A) \leq n\). For the reverse inequality, suppose that \(\mbds(A) < n\). Then, for every ideal \(J \subseteq A\), we have \((J^{\bir})^{n-1} \subseteq J\). Set \(J = (x) \subseteq A\). First, let us note that \(y^{n-1} \notin J\), since \(A/J = k[y]/(y^n)\). However, \(y \in J^{\bir}\). To see this, note that \(\frac{y}{x}\) is integral over \(A\). Indeed, \(\frac{y}{x}^n + \frac{a_1}{x}(\frac{y}{x})^{n-1} + \dots + \frac{a_n}{x^n} = 0\) and all \(\frac{a_i}{x^i} \in A\), hence \(\frac{y}{x} \in B\). It follows that \(y \in J^{\bir}\), since \(y \otimes 1 = 1 \otimes y = 1 \otimes x \frac{y}{x} = x \otimes \frac{y}{x} = 0\). Thus, \((J^{\bir})^{n-1} \nsubseteq J\), which is a contradiction to \(\mbds(A) < n\). 
   
    Finally, let \(f_n\) denote the degree \(n\) part of \(f\)l then  \( \operatorname{gr}_{\fm}(A)\cong k[X,Y]/(f_n).\) Its Hilbert series is \(\frac{1-t^n}{(1-t)^2},\) so \(e_{\fm}(A)=n\).
\end{proof}

\begin{remark}
   Note that for reduced plane curve singularities, the equality \(e_{\fm}(A) = \mbds(A)\) identifies faithfully flat descent of \(\mbds\) with a (known) case of Lech's Multiplicity Conjecture.
\end{remark}

\begin{corollary}\label{cor:gamma-infinite}
    Let \(k\) be an infinite field, then, using the notation from above, we have \(\gamma_{\bir}(A) = \mbds(A)\).
\end{corollary}
\begin{proof}
    If \(k\) is infinite, we don't need to extend \(k\) by a finite separable field extension. The claim then follows from the proof of Theorem \ref{thm:plane-curve-multiplicity}.
\end{proof}

The infinite field assumption is crucial, as the following example shows.

\begin{example}[A Noetherian excellent ring with \(\gamma_{\bir} \neq \mbds\)]\label{ex:gammanotmu}
    Swanson and Huneke observe that the maximal ideal of the following scheme is basic (see \cite[Example 8.3.2]{SwansonHuneke2006}), we use the same example to show that \(\gamma_{\bir} \neq \mbds\).
    Let \(A = k[[x,y]]/(xy(x+y))\) for \(k = \mathbb{F}_2\) and \(\fm = (x,y)A\). Then, \(\mbds(A) = 3\) by Theorem \ref{thm:plane-curve-multiplicity}. However, as we will see, \(\gamma_{\bir}(A) = 2\).
    For this, set \(C= k[[t]]\) note that the normalization \(B\) of \(A\) is isomorphic to \(C^3\), with normalization map 
    \[
    x \mapsto (0,t,t), \quad y \mapsto (t,0,t).
    \]. From now on, we identify \(A\) with its image inside of \(B\), and use \(t\) for the element \((t,t,t) \in B\). Now, set \(D = \{(a_1,a_2,a_3) \in k^3 \ a_1 + a_2 + a_3 = 0\}, \ \mathbf{1} = (1,1,1). \) One can see, via a direct calculation, that \(A = k\mathbf{1} \oplus tD \oplus t^2B, \ \fm = tD \oplus t^2B \) and \(\fm^2 = t^2B\). By \cite[Lemma 4.3, Lemma 4.4]{ma2026briancconskodatheorempseudorationaldu}, we then have \(J^{\bir} = JB \cap A\) for every ideal \(J \subseteq A\). Moreover for \(I = JB\), we have \(t^2I \subseteq J(t^2B) \subseteq J\), since \(t^2B \subseteq A\).
    Note, that since \(\mbds(A) = 3\), \(A\) is not a BDS, hence \(\gamma_{\bir}(A) \geq 2\) by Theorem \ref{thm:bdspreclosureeq}. Thus, it will be enough to show that \((J^{\bir})^2 \subseteq J\) for every ideal \(J \subseteq A\). If \(J = A\), then this is clear, hence assume that \(J \subseteq \fm\). Let \(L \subseteq D\) be the image of \(J\) under the vector-space isomorphism \(\fm/\fm^2 \cong D\). If \(\dim_k L = 2\), then \(J = \fm\) by Nakayama's Lemma, and \(J^{\bir} = \fm\) follows.
    If \(\dim_k L = 0\), then \(J \subseteq \fm^2 = t^2B\). In particular, \(I \subseteq t^2B\). It follows that \((J^{\bir})^2 \subseteq I^2 \subseteq t^2I  \subseteq J\).
    Finally, we consider the case \(\dim_k L = 1\). Note that every non-zero vector of \(D\) has exactly one coordinate which is equal to zero. Thus, after permuting the factors of \(B\), we may assume that \(L = k(0,1,1)\), and we write \(l = (0,t,t)\). Note, that there exists an element \(h \in \fm^2 = t^2B\), such that \(a = l +h \in J\) (since \(\dim_k L = 1\)).  Moreover, one can see that \(I = I_1 \times tC \times tC\) for \(I_1 \subseteq t^2C\). 
    Set \(N = I \cap t^2B = I_1 \times t^2C \times t^2C\). Using the identity \(J^{\bir} = I \cap A\), it follows that \(J^{\bir} = kl + N\). Observe that \(I_1^2 \subseteq t^2I_1\), hence \(lN \subseteq t^2I \subseteq J\) and \(N^2 \subseteq t^2I \subseteq J\). Finally, note that \(l \in I\), so \(h = a - l \in N\). Therefore, \(l^2 = la -lh \in J\). Combining all these yields \((J^{\bir})^2 \subseteq J\).
    
\end{example}

Let us now list \(\mbds\) for several plane curve singularities. For each equation \(f\),
assume that \(A_f=k[[x,y]]/(f)\) is reduced.
Then the following values follow from
\(\mbds(A_f)=\operatorname{ord}_{(x,y)}(f)\).
The ADE labels refer to the standard normal forms over
an algebraically closed field of characteristic zero.

\begingroup
\renewcommand{\arraystretch}{1.15}

\begin{longtable}{@{}lll@{}}
    \caption{Values of \(\mbds\) for reduced plane curve singularities.}
    \label{table}\\
    \toprule
    Type & Equation \(f\) & \(\mbds(A_f)\) \\
    \midrule
    \endfirsthead

    \multicolumn{3}{c}{Table \thetable\ (continued)}\\
    \toprule
    Type & Equation \(f\) & \(\mbds(A_f)\) \\
    \midrule
    \endhead

    \midrule
    \multicolumn{3}{r@{}}{\footnotesize Continued on the next page}\\
    \endfoot

    \bottomrule
    \endlastfoot

    Smooth point
        & \(y\) & \(1\) \\
    Node (\(A_1\))
        & \(xy\) & \(2\) \\
    Ordinary cusp (\(A_2\))
        & \(x^2-y^3\) & \(2\) \\
    Tacnode (\(A_3\))
        & \(x^2-y^4\) & \(2\) \\
    Ramphoid cusp (\(A_4\))
        & \(x^2-y^5\) & \(2\) \\
    \midrule
    \(A_q\), \(q\geq 1\)
        & \(x^2+y^{q+1}\) & \(2\) \\
    \(D_q\), \(q\geq 4\)
        & \(y(x^2+y^{q-2})\) & \(3\) \\
    \(E_6\)
        & \(x^3+y^4\) & \(3\) \\
    \(E_7\)
        & \(x(x^2+y^3)\) & \(3\) \\
    \(E_8\)
        & \(x^3+y^5\) & \(3\) \\
    \midrule
    Ordinary \(r\)-fold point
        & \(f_r+h\) & \(r\) \\
    Two smooth branches
        & \(y(y-x^s)\) & \(2\) \\
    Monomial plane branch
        & \(x^a-y^b\) & \(\min\{a,b\}\) \\
    The family \(k[[t^n,t^{n+1}]]\)
        & \(x^n-y^{n+1}\) & \(n\) \\
    \midrule
    Arbitrary reduced plane curve
        & \(f\) & \(\operatorname{ord}_{(x,y)}(f)\) \\
\end{longtable}
\endgroup

In the ordinary \(r\)-fold point row, \(r\geq 2\) and
\(f_r=\prod_{i=1}^{r}(y-\lambda_i x),\) \(h\in(x,y)^{r+1}k[[x,y]],\) where the \(\lambda_i\in k\) are pairwise distinct.
For the two smooth branches, \(s\geq 1\) is their intersection
multiplicity. In the monomial branch row, \(a,b\geq 2\) and
\(\gcd(a,b)=1\); in the family \(k[[t^n,t^{n+1}]]\), \(n\geq 2\).

Finally, note that using the local-to-global formula, and completion invariance, one can compute \(\mbds(k[x,y]/(f))\). For example, the node \(A= k[x,y]/(xy)\) is regular outside of the origin, hence \(\mbds(A_{\fp}) = 1\) for \(\fp \neq (x,y)\). By completion invariance, \(\mbds(A_{(x,y)}) = \mbds(\hat{A}_{(x,y)}) = 2\). Thus, \(\mbds(A) = 2\).

\begin{example}[A Noetherian ring with \(\mbds = \infty\)]\label{ex:noethinfinitembds}
    Let \(R = k[t_n^n, t^{n+1}_n \ | \ n \geq 2]\). While \(R\) is not Noetherian, we can use a Nagata localization technique. Indeed, set \(S = R \setminus \bigcup_i \fp_i\), where \(\fp_i = (t^i_i, t^{i+1}_i)\) and \(\fm_i = S^{-1}\fp_i\). Then, \(A = S^{-1}R\) is Noetherian. This follows from \cite[Proposition 1]{Hochster1973NonopennessOL}.  The local rings of \(A\) are all Noetherian and excellent, and thus have finite \(\mbds\). However, \(\mbds(A_{\fm_i}) = i\), hence \(\mbds(A) = \infty\).
\end{example}

\section*{AI disclosure}
LLMs were used for proofreading, checking proofs, and literature research. Moreover, OpenAI's model GPT-6 Astra suggested generalizing Theorem \ref{thm:plane-curve-multiplicity} from the family \(k[[t^n, t^{n+1}]]\) to all reduced plane curve singularities. Anthropic's models Claude Opus~5.5 and Claude Fable 5.2 found Example \ref{ex:gammanotmu} (via a brute-force computer search over ideals, following by a proof by hand) and Example \ref{ex:non-local} respectively. The paper was written by its author, who takes full responsibility for its correctness.

\printbibliography

\end{document}